\documentclass[11pt,a4paper]{article}
\usepackage[T1]{fontenc}
\usepackage[utf8]{inputenc}
\usepackage{lmodern,microtype}
\usepackage[left=27mm,right=27mm,top=25mm,bottom=25mm]{geometry}
\usepackage{amsmath,amssymb,amsthm,booktabs,graphicx}
\usepackage{placeins}
\usepackage[numbers,sort&compress]{natbib}
\usepackage[colorlinks=true,linkcolor=blue,citecolor=blue,urlcolor=blue]{hyperref}
\hypersetup{pdftitle={Upper bounds for the number of phylogenetic trees displayed by a reticulation-visible network},
 pdfauthor={Miquel Pons Viver},
 pdfkeywords={phylogenetic networks, reticulation visibility, displayed trees, reticulate evolution, extremal combinatorics}}
\newtheorem{theorem}{Theorem}[section]
\newtheorem{lemma}[theorem]{Lemma}
\newtheorem{proposition}[theorem]{Proposition}
\newtheorem{corollary}[theorem]{Corollary}
\theoremstyle{remark}
\newcommand{\M}{M_{\mathrm{RV}}}
\newcommand{\E}{\mathbb E}
\newcommand{\ind}{\mathbf1}
\title{Upper bounds for the number of phylogenetic trees displayed by a reticulation-visible network}
\author{Miquel Pons Viver}
\date{}
\begin{document}
\maketitle
\begin{abstract}
Displayed trees describe the tree topologies represented by a phylogenetic
network. For binary reticulation-visible networks with $n$ labelled leaves
and $r$ reticulations, we determine upper bounds on the number of displayed
trees for every admissible pair $(n,r)$. For each $n\ge4$, these bounds
are sharp for more than five ninths of the admissible values of $r$.

We first identify the exact boundary of the saturation regime:
for $n\ge4$, the maximum $M_{\mathrm{RV}}(n,r)$ equals the switching
bound $2^r$ precisely when
$r\le n-1+\lfloor(n-1)/6\rfloor$.
For the same range of $n$, writing $k=3n-3-r$, we also obtain the exact
formula
$M_{\mathrm{RV}}(n,3n-3-k)=2^{n-1}(5/4)^k-1$ throughout
$0\le k\le\lfloor(n-1)/2\rfloor$.
In this upper band, the maximum decreases as $r$ increases at fixed $n$.
For $n\ge5$, we also determine the exact maximum on the first line
below this band, where a structural obstruction leads to separate
formulas for even and odd $n$.

A decoupling inequality for component display sets gives the uniform
bound $d(N)<18^{(n-1)/3}$, where $d(N)$ denotes the number of displayed
trees, together with quantitative losses beyond switching saturation
and outside the upper band.

Explicit constructions, decoded by labelled cherries and rooted triples,
establish sharpness in the exact regimes.

The same saturation threshold holds for general binary networks,
and every network attaining $2^r$ is reticulation-visible. If
$u$ reticulations are invisible, then $d(N)\le2^r-u$; if $u>0$ and
$r\ge n\ge4$, then $d(N)\le2^r-2$. For every $n\ge7$, removing the
visibility condition strictly increases the maximum at the first
reticulation count beyond saturation.
\end{abstract}

\section{Introduction}
Hybridization and horizontal gene transfer give rise to reticulate
evolutionary histories, which can be represented by phylogenetic networks.
The trees represented within a network connect its reticulate structure
to tree-based descriptions of ancestry. This connection underlies methods
that reconstruct a network from a collection of trees, as well as the
tree-containment question of whether a proposed network displays a given
tree \cite{ZYN2016,BS2016}. These problems motivate a quantitative question:
how many distinct tree topologies can a network represent when the numbers
of sampled taxa and reticulation vertices are prescribed?

For a rooted binary phylogenetic network $N$, let $\mathcal T(N)$ be its
set of displayed rooted binary trees and put $d(N)=|\mathcal T(N)|$.
Choosing one incoming arc at each of its $r$ reticulations gives $2^r$
switchings, but different switchings can yield the same reduced tree.
Thus $d(N)\le2^r$, and the size of the display set depends on the
arrangement of the reticulations as well as their number. Extremal bounds
quantify this topological capacity. In a reconstruction requiring a
candidate to display all input trees, an upper bound below the number of
distinct input topologies excludes every candidate with the specified
parameters and structural restrictions.

We consider \emph{reticulation-visible} networks: every reticulation lies
on every root-to-leaf path to at least one leaf. This is a graph-theoretic
condition linking each reticulation to a sampled taxon. The class contains
tree-child networks, admits a polynomial-time tree-containment algorithm,
and has at most $3n-3$ reticulations on $n$ leaves \cite{BS2016}.
Its component structure connects it to tree-child networks
\cite{GYZ2019,CF2024}. We study
\begin{equation}\label{eq:def-M}
 \M(n,r)=\max\{d(N):N\text{ is binary reticulation-visible with }n
 \text{ leaves and }r\text{ reticulations}\}.
\end{equation}
Leaves are individually labelled, networks are simple, and triangles are allowed.
Displayed trees are taken on the full leaf set and identified up to
label-preserving isomorphism. For the RV class, the admissible integer
pairs satisfy $n\ge2$ and $0\le r\le3n-3$.

The biological interpretation concerns topological compatibility.
Incomplete lineage sorting can produce gene genealogies outside the
display set, and probabilistic models combining coalescence with
reticulation incorporate branch lengths and inheritance probabilities
\cite{YDN2012,ZYN2016}.
Our function counts displayed topologies without assigning probabilities
to switchings or trees. The fair choices used in the proofs are auxiliary
counting devices.

For tree-child networks, Murakami and Semple proved the sharp upper bound
$2^{n-1}-1$ \cite{MS2026}; Semple and Wicke obtained a sharp lower bound
under a triangle-free assumption \cite{SW2026}. We consider the larger RV
class while fixing both $n$ and $r$.

\paragraph{Main results.}
Theorem~\ref{thm:saturation} characterizes attainment of $2^r$ by the
threshold
\begin{equation}\label{eq:Rstar-intro}
 R_*(2)=0,\qquad R_*(3)=1,\qquad
 R_*(n)=n-1+\left\lfloor\frac{n-1}{6}\right\rfloor\quad(n\ge4).
\end{equation}
The denominator six has a local explanation: after all external ports
are removed, a component with at most six ordinary ports, all repeated,
has coincident choices. Suitable seven-port components avoid such
coincidences. A global component budget translates this obstruction into
the exact threshold.
At the opposite end of the reticulation range,
Theorem~\ref{thm:defect-strip} proves, for $n\ge4$,
\begin{equation}\label{eq:strip-intro}
 \M(n,3n-3-k)=2^{n-1}(5/4)^k-1,
 \qquad 0\le k\le\left\lfloor\frac{n-1}{2}\right\rfloor.
\end{equation}
The two bands describe different effects of reticulation. Within the
saturation band, each increase in $r$ doubles the maximum. Within the
upper band, whenever $r$ and $r+1$ both lie in its range,
\[
 \M(n,r+1)+1=\frac45\bigl(\M(n,r)+1\bigr).
\]
Thus the maximum strictly decreases with $r$ in that regime. These are
maxima over networks with \emph{exactly} $r$ reticulations: the statement
compares parameter classes, rather than a prescribed modification of an
individual network. Near maximal reticulation, the component budget
forces enough redundant choices to reduce the extremal display set.

Theorem~\ref{thm:adjacent-line} determines the first line immediately
below that upper band,
$r=\lceil5(n-1)/2\rceil-1$, for all $n\ge5$:
\begin{equation}\label{eq:adjacent-intro}
 \begin{aligned}
 \M(2k,5k-3)&=12\cdot5^{k-2}-1,\\
 \M(2k-1,5k-6)&=6\cdot5^{k-2}-2,
 \end{aligned}
 \qquad k\ge3.
\end{equation}
The parity dependence arises from the different incidence budgets.
In the odd case, attaining the upper bound on the number of
effective states requires two ternary components to share both
of their external reticulation children. This configuration
forces a loss of at least two states when passing to distinct
displayed trees.
For $n\ge5$, the three disjoint exact regimes cover
$n+\lfloor(n-1)/6\rfloor+\lfloor(n-1)/2\rfloor+2$ of the $3n-2$
admissible values of $r$, a proportion strictly greater than $5/9$ that
converges to $5/9$. For $n=4$, the two bands cover six out of ten values.

Finally, let $M_{\mathrm{PN}}(n,r)$ be the corresponding maximum over
all simple rooted binary networks, without the visibility condition.
Corollary~\ref{cor:pn-saturation} shows that the switching-saturation
threshold is unchanged. Nevertheless, Theorem~\ref{thm:pn-separation}
proves that
\[
 M_{\mathrm{PN}}(n,R_*(n)+1)>\M(n,R_*(n)+1)
 \qquad(n\ge7).
\]
Thus every binary network attaining the switching bound $2^r$
is reticulation-visible. In contrast, for $n\ge7$, no
reticulation-visible network attains the maximum over all binary
networks at $r=R_*(n)+1$.

\paragraph{Method and organization.}
We use the component representation of RV networks
\cite{GYZ2019,CF2024} to separate local tree choices from the
external choices connecting components.
Section~\ref{sec:components} explains this representation and proves an
elementary decoupling inequality for increasing local display-set functions.
The main difficulty is then to control which effective choices yield the
same global tree. Sections~\ref{sec:saturation}--\ref{sec:adjacent-line}
combine local obstructions with explicit constructions; their outputs
recover the choices through labelled cherries and rooted triples.

\begin{figure}[t]
 \centering
 \includegraphics[width=.93\textwidth]{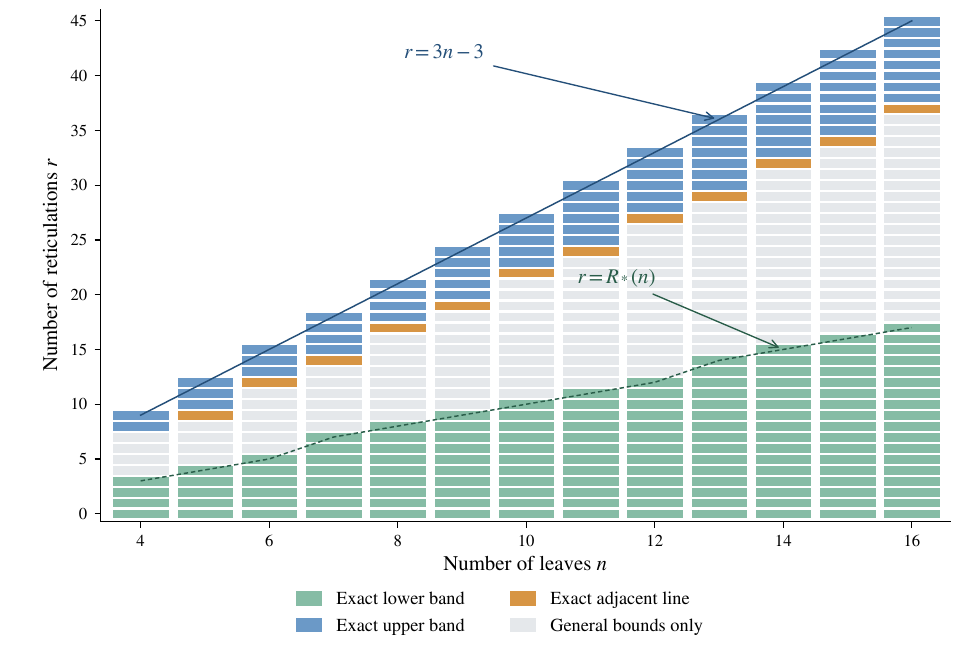}
 \caption{RV parameter regimes covered by the exact formulas, shown for
 $4\le n\le16$. The lower band is $r\le R_*(n)$ and the upper band is
 $r\ge\lceil5(n-1)/2\rceil$. The highlighted adjacent line is
 $r=\lceil5(n-1)/2\rceil-1$ for $n\ge5$.
 Grey cells are outside these exact regimes; the general bounds apply
 there as well.}
 \label{fig:regions}
\end{figure}

Section~\ref{sec:general-bound} combines the uniform exponential bound
$d(N)<18^{(n-1)/3}$ with quantitative losses beyond saturation and
outside the upper band. The constants in the uniform bound and in the
loss beyond saturation come from local inequalities, without a claim of
global optimality. Figure~\ref{fig:regions} shows the regimes covered by the
exact RV formulas. The central region remains open in general.
Section~\ref{sec:beyond-rv} extends the saturation result to all binary
networks, derives bounds in terms of invisible reticulations and
establishes strict separation immediately beyond saturation by explicit
caterpillar constructions and grafting.

\section{Components and display sets}\label{sec:components}
A binary rooted phylogenetic network is a finite acyclic digraph with
one root of outdegree two, labelled leaves of indegree one, and internal
vertices of degrees $(1,2)$ or $(2,1)$. Vertices of the latter type are
reticulations. We suppress a planted root edge when present; this does
not change the parameters or the display set. A reticulation is
\emph{visible} if it dominates a leaf, that is, belongs to every path
from the root to that leaf. A network is \emph{tree-child} if each
non-leaf vertex has a non-reticulation child.
A \emph{switching} chooses one incoming arc at every reticulation;
unlabelled dead ends are pruned and unary vertices are suppressed.

\begin{figure}[!t]
 \centering
 \includegraphics[width=\textwidth]{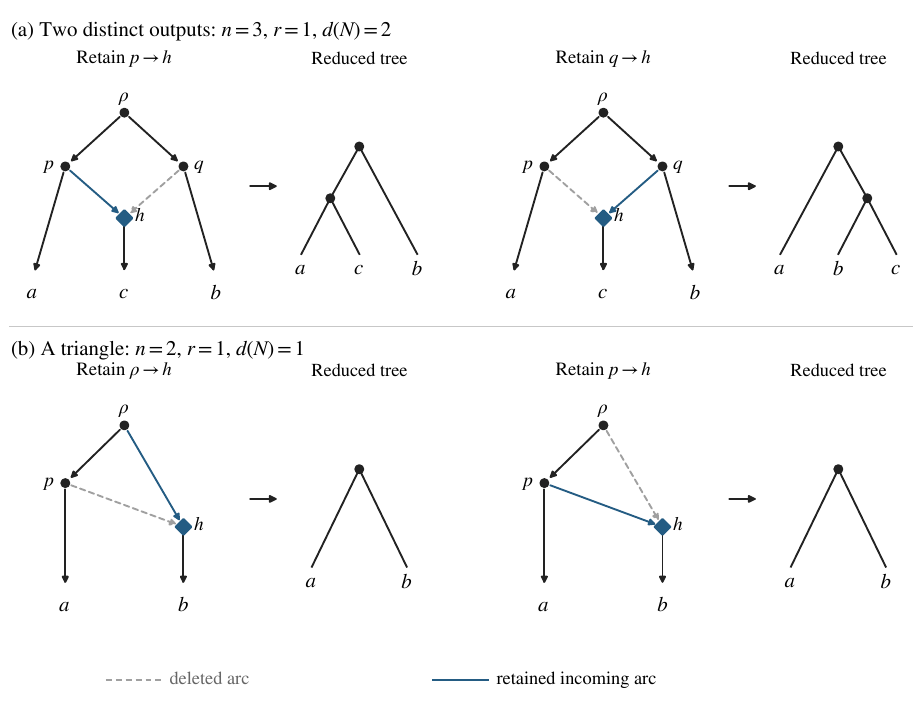}
 \caption{Switchings and their displayed trees in two complete RV networks.
 Each original network is drawn twice, once for each choice at $h$.
 The grey dashed arc is deleted; the blue incoming arc is retained.
 The reduction arrows suppress unary vertices, including a root of
 outdegree one when necessary. The two outputs in (a) are distinct,
 whereas those in (b) coincide. Circles denote tree vertices and
 diamonds reticulations; leaf labels mark terminal arc ends.}
 \label{fig:switching-examples}
\end{figure}

Figure~\ref{fig:switching-examples} follows this reduction on two complete
networks. With three leaves, the two choices at $h$ retain respectively
$p\to h$ and $q\to h$, producing $((a,c),b)$ and $(a,(b,c))$.
For the two-leaf triangle, both choices produce $(a,b)$.
When $p\to h$ is retained in that triangle, the root first has
outdegree one and is suppressed along with the other unary vertices.
Thus the examples distinguish counting switchings from counting their
reduced outputs.

\paragraph{From a network to local components.}
The component representation of Chang--Fuchs
\cite[Section~2 and Appendix]{CF2024}, based on \cite{GYZ2019},
separates a network into a smaller directed skeleton and local
replacements. We use its following normalized form. The skeleton $H$
is a simple semibinary tree-child network: its reticulations have
degrees $(2,1)$, and its tree vertices may have outdegree greater than
two. Each tree vertex $v$ is replaced by a one-component network,
whose reticulations lie immediately above distinct terminal ports.
Grafting these replacements according to $H$ recovers $N$.

A compressed vertex of indegree two and outdegree at least two is
split into a reticulation followed by a tree vertex, as in the appendix
of \cite{CF2024}. The connecting edge is artificial and receives no
internal mark. This normalization distinguishes an existing external
parent choice from the local component below it; it does not add a
reticulation to $N$.

At a tree vertex $v$ of $H$, a port is \emph{external} if it leads to
a skeleton reticulation, and \emph{ordinary} if it leads to a leaf or
a tree vertex. Write $a_v,b_v$ for these two port counts and $j_v$ for
the number of reticulations inside the local replacement. The tree-child
property gives $b_v\ge1$, and $a_v+b_v\ge2$ before any restriction.
An internal reticulation is recorded by a \emph{mark} on its ordinary
port, so $j_v\le b_v$. Ordinary ports leading to tree vertices are
marked; those ending in leaves may be marked or unmarked. External
ports are unmarked: their parent choice is already recorded in $H$.
External reticulations join distinct components.

\paragraph{Templates and an example.}
Opening each internal reticulation duplicates its terminal port.
A local component is therefore represented by a binary tree with
$j_v$ duplicated labels and all other labels single. Choosing one
occurrence of each duplicated label and suppressing unary vertices
gives a local displayed tree. Equal-label cherries are excluded in a
simple local network. This is the usual doubly labelled tree
representation \cite{GRZ2020,FYZ2022}.

\begin{figure}[t]
 \centering
 \includegraphics[width=\textwidth]{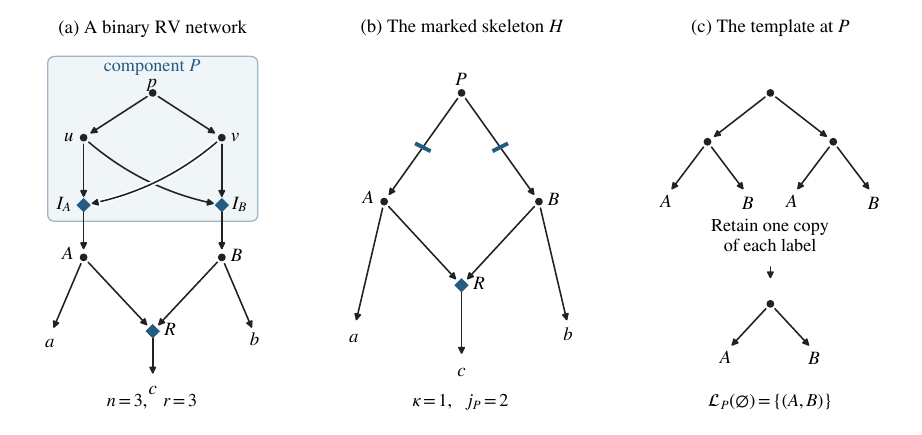}
 \caption{A network, its marked skeleton and one local template.
 Circles denote tree vertices and diamonds reticulations; leaf labels
 mark the terminal ends of arcs. The shaded region is the local
 replacement at $P$. Its two internal reticulations become the two
 transverse marks in $H$, while the external reticulation $R$ remains
 a vertex of $H$. Opening $I_A,I_B$ gives the template in (c);
 all four choices reduce to the same local tree $(A,B)$. Crossings
 without a vertex symbol are not vertices.}
 \label{fig:components}
\end{figure}

Figure~\ref{fig:components} illustrates all three descriptions.
The reticulations $I_A,I_B$ are internal to the replacement at $P$;
$R$ is external. At $P$, the port counts are
$(a_P,b_P,j_P)=(0,2,2)$, and the template is $((A,B),(A,B))$.
At each of $A,B$, the counts are $(1,1,0)$. The four choices at $P$
all give $(A,B)$, whereas the two choices at $R$ give the distinct
global trees $((a,c),b)$ and $(a,(b,c))$. This separation will let us
count local outputs before comparing the global trees obtained by grafting.

\paragraph{The component budgets.}
We now relate the local parameters to the global ones. Let $t$ be the
number of tree vertices of $H$ (equivalently, local replacements), let
$\kappa$ be the number of its reticulations, and set $m=n-1$.
Each skeleton reticulation has two incoming ports. Counting all arcs
leaving tree vertices then gives
\[
 \sum_v a_v=2\kappa,\qquad
 \sum_v(a_v+b_v)=n+t+\kappa-1,
 \qquad \sum_v b_v=n+t-1-\kappa.
\]
Let $s$ count the unmarked ordinary leaf ports. Every other ordinary
port is marked, whence $\sum_v j_v=\sum_v b_v-s$.
Define the ordinary-port excess $\delta=\sum_v(b_v-1)$ and the
outdegree excess $e=\sum_v(a_v+b_v-2)$. Substituting the preceding
counts yields
\begin{equation}\label{eq:budgets}
 \begin{gathered}
 m=n-1,\qquad \delta=m-\kappa=\sum_v(b_v-1),\qquad
 e=\sum_v(a_v+b_v-2),\\
 t=m+\kappa-e,\qquad r=\kappa+\sum_vj_v,\qquad
 k:=3m-r=\delta+e+s.
 \end{gathered}
\end{equation}
In particular, the reticulation defect $k$ splits into three
nonnegative quantities. In Figure~\ref{fig:components},
$(t,\kappa,s)=(3,1,2)$ and $(\delta,e,k)=(1,0,3)$.

\paragraph{Local display sets.}
For a subset $S$ of the external ports at $v$, let $\mathcal L_v(S)$ be
the set of local trees restricted to all $b_v$ ordinary ports and to $S$,
and put $f_v(S)=|\mathcal L_v(S)|$. Ordinary ports always survive an
external switching: following ordinary children in $H$ reaches a leaf
without using an incoming reticulation arc. Restriction induces a
surjection $\mathcal L_v(S')\to\mathcal L_v(S)$ when $S\subseteq S'$,
so $f_v$ is increasing. Moreover,
\begin{equation}\label{eq:local-trivial}
 f_v(S)\le2^{j_v}\le2^{b_v},\qquad
 f_v(S)=1\quad\text{if }b_v+|S|\le2.
\end{equation}

The next bound separates two possible losses. Distinct internal
choices can already give the same local tree; the sets $\mathcal L_v$
record these coincidences exactly. Distinct tuples of local trees can
still give the same global tree after grafting, which accounts for
the first inequality below.

\begin{lemma}[Composition and decoupling]\label{lem:decoupling}
Let $F_v$ be the number of local trees obtained when the $a_v$ external
ports at $v$ are retained independently with probability $1/2$.
Then
\begin{equation}\label{eq:product-bound}
 d(N)\le\sum_{\eta\in\{0,1\}^{\kappa}}
          \prod_v f_v(S_v(\eta))
       \le2^\kappa\prod_v\E F_v.
\end{equation}
Here $S_v(\eta)$ is the set of ports selected by the actual external
switching $\eta$.
\end{lemma}
\begin{proof}
Perform the internal switching choices first, retaining all local ports,
and then perform the external choices. Reducing a tree and restricting
its leaf set commute; so do reduction and grafting at labelled ports.
Thus, for each $\eta$, the global display set is exactly the image of
$\prod_v\mathcal L_v(S_v(\eta))$ under grafting. This proves the first
inequality, including degenerate restrictions with equal-label cherries.

For the second, choose each external parent equiprobably. Its two
incidence indicators are complementary and occur at distinct components.
Condition on all other indicators. If the two affected local factors
have values $A_0\le A_1$ and $B_0\le B_1$, their average is
$(A_1B_0+A_0B_1)/2$. Replacing these indicators by independent fair bits
increases the average by
\[
 \frac{(A_1-A_0)(B_1-B_0)}4\ge0.
\]
All other factors are nonnegative. Repeat for every reticulation.
The final incidence indicators are independent, so the expectation
factorizes. Artificial states created by this decoupling need not be
global switchings; the local functions are defined on every port subset.
\end{proof}

\section{When all switchings are distinct}\label{sec:saturation}

Call a network \emph{injective} if its $2^r$ switchings display distinct
trees. We first record the only local ingredients needed for the
saturation threshold. A \emph{template} is a rooted binary tree in which
each port label occurs once or twice; a switching retains one occurrence
of each label and suppresses unary vertices. To realize the local network,
delete the two occurrences of each repeated label, connect their parents
to a new reticulation, and attach the labelled port below it.
A cherry of equal labels is excluded when constructing a simple network,
but is allowed in the obstruction below.

The proof has a local and a global step. First, when all labels are
repeated, six or fewer ports force a collision, while seven ports can
avoid one. We then count how many components can have at least seven
ordinary ports. In an injective network, each such component may
contribute one reticulation beyond the baseline $b_v-1$; the leaf budget
bounds how many such components can occur. The same local constructions
attain that budget by grafting.

\begin{lemma}\label{lem:local-injectivity}
A template on $b\le6$ labels, all repeated, is not injective.
There are injective templates on $c$ labels with $c-1$ repeated labels
for $4\le c\le6$, and with all $c$ labels repeated for every $c\ge7$.
\end{lemma}

\begin{proof}
For the obstruction, induct on $b$, starting with the immediate
one-label case. Partition the labels into those occurring only in the
left root subtree, only in the right, and once in each. If some label
occurs only on the left, send every split label to the right. The left
subtree then contains a nonempty proper set of fully repeated labels.
By induction its choices collide, and this collision persists after
fixing the choices on the right. The symmetric case is identical.

It remains to consider a template $(L,R)$ in which $L,R$ are ordinary
trees on the same set $X$. Write $L|_S$ for restriction to $S$. A mixed
choice $S$ displays $(L|_S,R|_{X\setminus S})$. Complementary mixed
choices coincide whenever both $S$ and $X\setminus S$ are
\emph{agreement sets}, meaning $L|_S=R|_S$.
Furthermore, if a root child clade of $L$ is an agreement set, the pure
choice displaying $L$ coincides with a mixed choice; likewise for $R$.
Every set of one or two labels is an agreement set. Thus a collision
exists for $b\le5$, and also for $b=6$ unless both root splits have
sizes $3+3$. If those splits agree, choose $S$ with two labels from
one side and one from the other: both complementary triples agree.
If the splits differ, their intersection sizes are $1,2,2,1$, up to
renaming sides. The union of the two size-two intersections restricts
in both trees to the same balanced quartet; its two-label complement
also agrees. Again complementary choices collide.

For the constructions, the template
\[
 \bigl((((a,b),c),d),((a,c),b)\bigr)
\]
has three repeated labels and the following eight distinct outputs:
\[
\begin{array}{ll}
 (((a,b),c),d),&(((a,b),d),c),\\
 (((a,c),d),b),&((a,d),(b,c)),\\
 (((b,c),d),a),&((a,c),(b,d)),\\
 ((a,b),(c,d)),&(((a,c),b),d).
\end{array}
\]
To add a new repeated label $x$, place one occurrence next to the
unrepeated label $d$ and the other as the second child of a new root.
Deleting $x$
recovers the old output; for a fixed old choice, the two new outputs
have respectively the cherry $\{d,x\}$ and the outgroup $x$.
They are distinct, and $d$ remains unrepeated. Two repetitions give
the required five- and six-label templates.

For seven repeated labels, take the template $(L,R)$ with
\[
\begin{aligned}
 L&=\bigl((((c,f),e),g),((a,b),d)\bigr),\\
 R&=\bigl((((c,g),b),e),((d,f),a)\bigr).
\end{aligned}
\]
Direct restriction gives precisely these agreement sets of size
at least three, writing concatenation for a set of labels:
\[
\begin{array}{c|l}
3&acd,\ ace,\ ade,\ cde,\ acg,\ bcg,\ adg,\ cdg,\ aeg,\ deg,\\
4&acde,\ acdg,\ adeg.
\end{array}
\]
There are no larger agreement sets. The complements of the three
four-label sets are $bfg,bef,bcf$, none of which agrees. Thus no
partition of $X$ has two nonempty agreement blocks. The root child
clades $cefg,abd,bceg,adf$ are also absent from the list.

These checks exclude every collision: the root split of a mixed
output determines its choice up to complementation; a pure output
can equal a mixed one only if a root child clade is an agreement
set; and $L\ne R$. Hence all $2^7$ choices are distinct.
To extend such a template, attach a new label $x$ next to any leaf
in each of $L,R$. Deleting $x$ recovers the old choice. If old labels
remain on both sides, the two choices for $x$ give different root
splits; if they all remain on one side, $x$ is respectively in a
cherry and an outgroup. This preserves injectivity and the form
$(L,R)$, proving the assertion for every $c\ge7$.
All constructions avoid equal-label cherries.
\end{proof}

\begin{lemma}[Loss in a fully repeated component]\label{lem:repeated-loss}
For a template on $b$ labels, all repeated, the number of distinct
outputs is at most $1,1,3,14,30,63$ for $b=1,2,3,4,5,6$, respectively.
These bounds allow equal-label cherries.
\end{lemma}
\begin{proof}
The cases $b\le3$ follow from the total number of trees, and the
case $b=6$ from Lemma~\ref{lem:local-injectivity}. It suffices to
show a loss of at least two switchings for $b=4,5$, in that order.

Partition the labels at the root into $A$, occurring only on the
left, $B$, occurring only on the right, and $C$, occurring once
on each side. If $A,B$ are nonempty, fix all labels of $C$ on the
right. The left side has $|A|<b$ fully repeated labels and is not
injective by Lemma~\ref{lem:local-injectivity}. Each of the
$2^{|B|}\ge2$ choices on the right therefore gives a pair of
coincident switchings. This loses at least two from $2^b$.

Suppose next, up to symmetry, that $A$ is nonempty and $B$ is empty.
Then $C$ is nonempty. If $|A|\ge2$, fix all labels of $C$ on the
right. The fully repeated left restriction has at most $1,3,14$
outputs for $|A|=2,3,4$, respectively; the last bound is available
from the preceding four-label case. Each is at most
$2^{|A|}-2$. If $A=\{x\}$, fixing all labels of $C$ on the right
loses one switching. Fixing one label $y\in C$ on the left and
all other labels of $C$ on the right loses another: both occurrences
of $x$ give the same two-leaf restriction on $\{x,y\}$. These two
blocks of switchings are disjoint.

Finally, if $A=B=\varnothing$, the template is $(L,R)$ for ordinary
trees on the same $b$ labels. Each of $L,R$ has a root child clade
of at most two labels. Its restriction agrees in both trees, so the
pure output already occurs among the mixed choices: keep that clade
on the opposite side and its complement on the original side.
Thus neither of the two pure choices adds an output to the
$2^b-2$ mixed choices. In every case the claimed loss follows.
\end{proof}

\begin{theorem}\label{thm:saturation}
Set
\[
 R_*(2)=0,\qquad R_*(3)=1,\qquad
 R_*(n)=n-1+\left\lfloor\frac{n-1}{6}\right\rfloor\quad(n\ge4).
\]
For every admissible pair $(n,r)$,
\[
 \boxed{M_{\mathrm{RV}}(n,r)=2^r
       \quad\Longleftrightarrow\quad r\le R_*(n).}
\]
\end{theorem}

\begin{proof}
Suppose first that $N$ is injective. Use its normalized component
decomposition~\cite{CF2024}, with $\kappa$ external reticulations,
$b_v$ ordinary ports and $j_v\le b_v$ internal reticulations at
component $v$. Put $m=n-1$. We use the component identities
\[
 r=\kappa+\sum_vj_v,\qquad
 \sum_v(b_v-1)=m-\kappa.
\]
For a fixed component $v$, choose the other parent of every external
reticulation having a parent at $v$. This can be done simultaneously,
since the two parents belong to different components. Fix all other
choices except the $j_v$ internal ones. All external ports of $v$
disappear, while all its ordinary ports remain. Two internal choices
that agree on these $b_v$ ports would give the same global tree.
Consequently the restricted template must be injective.
Lemma~\ref{lem:local-injectivity} implies $j_v\le b_v-1$ when $b_v\le6$;
in all other cases we use $j_v\le b_v$.

Let $h$ count components with $b_v\ge7$. Then
\[
 r\le \kappa+\sum_v(b_v-1)+h=m+h,
 \qquad 6h\le m-\kappa\le m.
\]
This proves $r\le m+\lfloor m/6\rfloor$. For $n=2,3$, the total
numbers of rooted binary trees are one and three, giving the sharper
bounds $r\le0,1$, respectively.

To attain the threshold for $4\le n\le6$, use the corresponding
single component from Lemma~\ref{lem:local-injectivity}.
For $n\ge7$, write $m=6q+t$, where $q\ge1$ and $0\le t\le5$.
Graft together $q-1$ fully repeated seven-port components and one
fully repeated $(7+t)$-port component, each supplied by the lemma.
A graft replaces a leaf by the root of the next component. It adds
$c-1$ leaves and $c$ reticulations for a fully repeated $c$-port
component, so the resulting network has
\[
 n=1+6(q-1)+(6+t),\qquad
 r=7(q-1)+(7+t)=m+q=R_*(n).
\]
It is binary and simple. Visibility is preserved: a local witness
replaced by a graft can be replaced as witness by any leaf of that
graft. Each graft has a fixed leaf set forming a clade in every
output. Restricting to this clade recovers its local tree, and
contracting it recovers the previous tree. Thus local injectivity
gives global injectivity. A two-leaf tree handles $n=2$, and the
template $((a,b),(a,c))$ handles $n=3,r=1$.

Finally, fix $R_*(n)-r$ parent choices in a threshold construction.
The remaining $2^r$ switchings are still distinct. Delete the unused
arcs, prune unlabelled dead ends and suppress unary vertices, merging
parallel arcs if necessary. These operations preserve the display
set and give a binary simple network with at most $r$ reticulations.
Surviving reticulations remain visible, since their witness leaves
remain and every reduced path lifts to an original path.
If fewer than $r$ reticulations remained, the switching bound would
allow fewer than $2^r$ displayed trees. Therefore exactly $r$ remain,
and the reduced RV network is injective.
\end{proof}

\section{The high-reticulation regime}\label{sec:defect}

Write $m=n-1$ and $k=3m-r$. The defect $k$ measures the distance
from the maximum possible reticulation count. We first bound the number
of effective states using the local component functions. A collision in
a maximal tree-child refinement then makes the bound strict. The
constructions show that precisely one collision can remain throughout
the upper band.

\subsection{The defect bound}
\begin{lemma}\label{lem:defect-bound}
Every binary RV network with $n\ge2$ leaves and defect $k=3n-3-r$
satisfies
\begin{equation}\label{eq:defect-strict}
 d(N)<2^{n-1}(5/4)^k.
\end{equation}
If $n-1\ge2k$, this gives $d(N)\le 2^{n-1}(5/4)^k-1$.
\end{lemma}
\begin{proof}
For a component with $a$ external and $b$ ordinary ports, we claim
\begin{equation}\label{eq:defect-local}
 \E F\le2^{b-1}(5/4)^{a+2b-3}.
\end{equation}
If $b=1$, there are at most two local trees, and only one if at most
one external port survives. Thus
\[
 \E F\le2-(a+1)2^{-a}\le(5/4)^{a-1}.
\]
The last inequality is equality for $a=1,2$, is checked directly for
$a=3,4$, and follows from $\E F\le2$ for $a\ge5$. It is strict for
$a\ge3$. For $b\ge2$, the bound $F\le2^b$ proves a strict inequality
whenever $a+2b-3\ge4$. The remaining pairs
$(a,b)=(0,2),(1,2),(2,2),(0,3)$ have means at most
$1,2,11/4,3$, respectively, all strictly below the claimed bound.
Consequently, by \eqref{eq:product-bound} and \eqref{eq:budgets},
\begin{equation}\label{eq:defect-product}
 d(N)\le2^m(5/4)^{e+\delta}\le Q:=2^m(5/4)^k.
\end{equation}

If $s>0$ or any local estimate is strict, then $d(N)<Q$. Otherwise
$s=\delta=0$, $\kappa=m$, and all components are binary or ternary
with one ordinary port. Each ternary must display two distinct triples.
For ordinary port $x$ and external ports $y,z$, only $(x,(y,z))$
fails to be tree-child when grafted. We may therefore choose a
tree-child local tree in every component. The resulting binary
tree-child refinement $B$ has $m$ reticulations. By the sharp
tree-child bound \cite[Theorem~1.1]{MS2026}, its $2^m$ switchings
include two that display the same tree.

To carry this collision into \eqref{eq:defect-product}, define the
effective state space
\[
 \Omega=\{(\eta,(T_v)_v):T_v\in\mathcal L_v(S_v(\eta))\}.
\]
It maps onto $\mathcal T(N)$, and $|\Omega|\le Q$. Each switching
of $B$ gives a distinct state of $\Omega$, so the displayed-tree map
has at least one collision. Thus $d(N)\le|\Omega|-1<Q$.
When $m\ge2k$, $Q=5^k2^{m-2k}$ is an integer, proving the last assertion.
\end{proof}

\begin{theorem}\label{thm:defect-strip}
For integers $n\ge4$, $k\ge0$ with $n\ge2k+1$,
\begin{equation}\label{eq:exact-defect}
 \M(n,3n-3-k)=2^{n-1}(5/4)^k-1,
\end{equation}
Equivalently,
\[
 \M(n,r)=5^{3n-3-r}2^{2r-5(n-1)}-1
 \quad\text{if }\left\lceil\frac{5(n-1)}2\right\rceil\le r\le3n-3.
\]
\end{theorem}
The upper bound is Lemma~\ref{lem:defect-bound}. We give constructions
for $n\ge2k+2$ and for the remaining boundary $n=2k+1$.
At $k=0$, the formula also follows by combining the maximal-reticulation
decompression of Chang--Fuchs~\cite[Appendix]{CF2024} with the sharp
tree-child bound of Murakami--Semple~\cite{MS2026}: each binary local
replacement has just one reduced tree and preserves the display set.
For positive defect, the additional local alternatives must be counted
and distinguished after grafting.

\subsection{Disjoint pairs: \texorpdfstring{$n\ge2k+2$}{n >= 2k+2}}
Put $m=n-1$. We use the extremal tree-child family $F_m$ of
Murakami--Semple \cite[Section~3]{MS2026}. Its leaves are
$a,b,x_1,\ldots,x_{m-1}$, its tree vertices are $p_i,q_i$, and its
reticulations are $r_i$. The root is $p_m$. Its arcs consist of
\[
\begin{gathered}
 p_m\to p_{m-1}\to\cdots\to p_1\to q_m,\qquad
 r_m\to q_{m-1}\to\cdots\to q_1\to a,\\
 p_m\to r_m,\quad q_m\to r_m,\quad q_m\to b,\qquad
 p_i\to r_i,\ q_i\to r_i,\ r_i\to x_i\quad(1\le i<m).
\end{gathered}
\]
This family displays $2^m-1$ trees, with exactly one double switching.
The construction below groups disjoint pairs of external choices.
An unchanged pair has four parent-choice patterns; the replacement
adds a fifth effective state, recognized by a labelled cherry. This
explains the factor $5/4$ for each unit of defect. The remaining task
is to show that these new states introduce no further coincidences.

When $m\ge2k+1$, contract $p_{2i}\to p_{2i-1}$ for $1\le i\le k$.
The $k$ resulting ternaries have disjoint external pairs, all with
leaf children. At each ternary, with ordinary port $x$ and external
ports $y=r_{2i}$ and $z=r_{2i-1}$, use the template
$(x,(y,(z,x)))$. Its two local trees are
\begin{equation}\label{eq:pair-options}
 T_0=(y,(z,x)),\qquad T_1=(x,(y,z)).
\end{equation}
Every remaining binary component uses $((x,y),x)$, with $x$ ordinary.
All components have one internal reticulation, so the reconstructed
network has $r=m+(2m-k)=3m-k$. The normalization gives a simple RV
network; alternatively, each internal reticulation is witnessed by
the leaf at the end of its ordinary path.

\begin{figure}[!t]
 \centering
 \includegraphics[width=\textwidth]{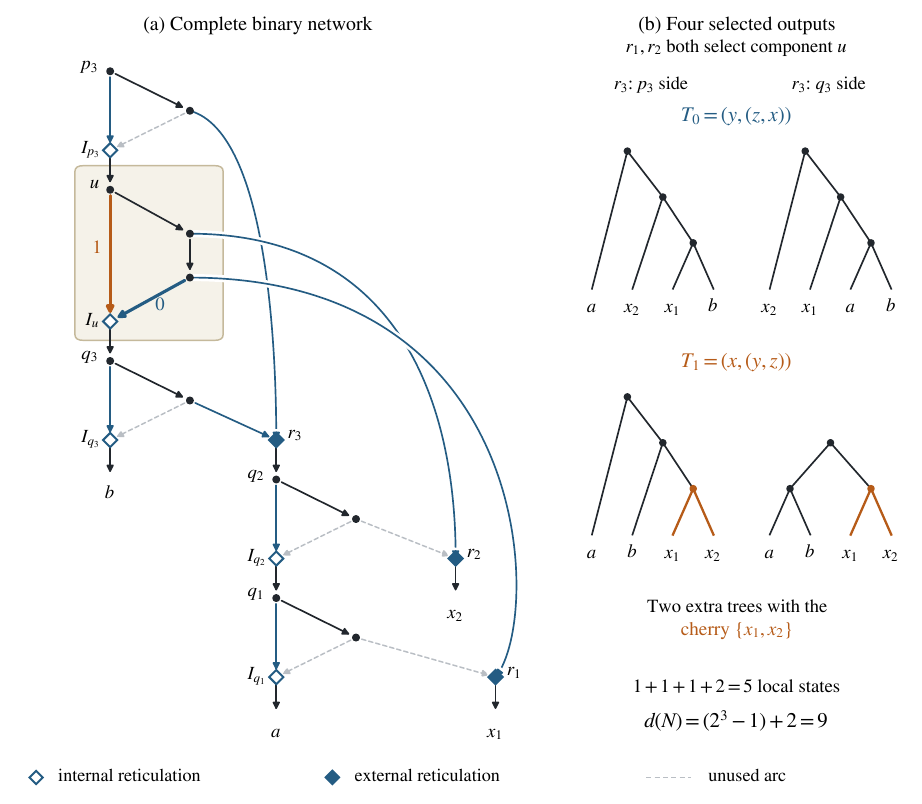}
 \caption{The disjoint-pair construction for $n=4$, $k=1$, and $r=8$.
 All vertices and arcs of the binary RV network are drawn.
 The shaded replacement expands the component $u$ obtained by
 contracting $p_2\to p_1$, with ports $(x,y,z)=(q_3,r_2,r_1)$.
 Grey dashed arcs are unused in all four illustrated switchings;
 choose the incoming arc marked $0$ or $1$ at $I_u$ to obtain $T_0$
 or $T_1$, respectively. Both incoming arcs of $r_3$ are drawn as
 alternatives: retain the one from the component named above the column.
 Pruning unlabelled dead ends and suppressing unary vertices gives
 the four trees on the right.
 The orange cherries identify the two additional outputs.}
 \label{fig:upper-example}
\end{figure}

\paragraph{A four-leaf example.}
For $m=3$ and $k=1$, contract $p_2\to p_1$ to a component $u$.
Figure~\ref{fig:upper-example} draws the complete binary network after
all templates have been expanded: it has four leaves, three external
reticulations and five internal ones.
Fix $r_1,r_2$ to select $u$. The two incoming arcs of $I_u$ retain
respectively the lower and upper copies of the ordinary port $x$,
giving $T_0$ and $T_1$ in \eqref{eq:pair-options}.
Together with the two choices at $r_3$, these give the four trees shown.
The two $T_1$ outputs contain the cherry $\{x_1,x_2\}$ and are additional
to the seven trees of the original refinement. Thus this example has
$d(N)=7+2=9$; the argument below explains how to recognize the analogous
additional states for any number of disjoint pairs.

The alternative $T_1$ is effective only when both external ports are
selected. It then creates the cherry
$P_i=\{x_{2i-1},x_{2i}\}$. Partition the effective states by the set
$J\subseteq[k]$ of such alternatives. For $J=\varnothing$, the
refinement is exactly $F_m$, giving $2^m-1$ trees. For nonempty
$J$, contract each $P_i$, $i\in J$, to a new leaf $c_i$. Every $c_i$
is forced to the upper chain. If $A$ is the set of upper labels and
$B$ the lower set, the two possible trees are
\[
 L(A)=C_P(A;(b,C_Q(B;a))),\qquad
 U(A)=(C_P(A;b),C_Q(B;a)),
\]
where $C_P,C_Q$ denote the ordered caterpillars along the chains and
$A\ne\varnothing$. In $L$, the clade below the parent of $b$ recovers
$B$; in $U$, the root side containing $b$ recovers $A$. The two forms
are disjoint: $L$ isolates an upper leaf at the root, whereas $U$
has two non-singleton sides when $B\ne\varnothing$, and isolates
$a$ when $B=\varnothing$. Thus this stratum has $2^{m-2|J|}$ trees.
The cherries among the specified pairs are exactly those in $J$,
since all other terminal cherries in the two caterpillars contain
$a$ or $b$. Hence strata are disjoint and
\[
 d(N)=(2^m-1)+\sum_{\varnothing\ne J\subseteq[k]}2^{m-2|J|}
      =5^k2^{m-2k}-1.
\]
For $k=0$, simply reconstruct $F_m$ with all ordinary ports marked.

\subsection{The boundary \texorpdfstring{$n=2k+1$}{n = 2k+1}}
For $k\ge2$, we construct a network with $2k+1$ leaves, $5k$
reticulations and $5^k-1$ displayed trees. At this boundary there is
one leaf fewer than the disjoint-pair construction requires. We use a
five-leaf seed with one ambiguous pair and extend it so that every new
pair contributes five effective states, while exactly one ambiguity
survives. Start with the skeleton whose ordinary child is listed first:
\begin{equation}\label{eq:boundary-seed}
\begin{array}{c|l|c|l}
P&U,R&R&A\\
U&V,S,T&S&C\\
V&e,R,W&T&d\\
A&B,S&W&a\\
B&b,T&&\\
C&c,W&&
\end{array}
\end{equation}
The root is $P$ and the leaves are $a,b,c,d,e$. At the binary vertices
use $((x,y),x)$. At $U$ use $((x,y),(x,z))$, where
$(x,y,z)=(V,S,T)$; at $V$ use $(((x,y),z),x)$, where
$(x,y,z)=(e,R,W)$. The local options are
\[
 U_0=((V,S),T),\quad U_1=((V,T),S),\qquad
 V_0=((e,R),W),\quad V_1=(e,(R,W)).
\]
Each ternary has five effective states: neither
external port, only the first, only the second, or both with either
local tree. Number these states $0,1,2,3,4$.
Direct reduction of the $25$ states shows a single coincidence,
between $(u,v)=(0,0)$ and $(0,1)$, both displaying
\[
 T_*=(((a,c),(b,d)),e).
\]
Here $R$ selects respectively $P$ and $V$. For completeness, the
outputs in rows $u=0,1,2,3,4$ and columns $v=0,1,2,3,4$ are
\[
\begin{array}{c|ccccc}
u\backslash v&0&1&2&3&4\\\hline
0&T_1&T_1&T_2&T_3&T_4\\
1&T_5&T_6&T_7&T_8&T_9\\
2&T_{10}&T_{11}&T_{12}&T_{13}&T_{14}\\
3&T_{15}&T_{16}&T_{17}&T_{18}&T_{19}\\
4&T_{20}&T_{21}&T_{22}&T_{23}&T_{24}
\end{array}
\]
where the following $24$ unordered rooted labelled trees are distinct:
\begin{center}
\small
\begin{tabular}{rl@{\qquad}rl}
\toprule
$i$&$T_i$&$i$&$T_i$\\\midrule
1&$(((a,c),(b,d)),e)$&13&$((((b,c),e),a),d)$\\
2&$(((b,d),c),(a,e))$&14&$((((b,c),a),e),d)$\\
3&$((((b,d),c),e),a)$&15&$((((a,c),e),d),b)$\\
4&$((((b,d),c),a),e)$&16&$(((a,c),(b,e)),d)$\\
5&$(((a,c),e),(b,d))$&17&$((((a,e),c),d),b)$\\
6&$(((b,d),e),(a,c))$&18&$((((b,e),a),c),d)$\\
7&$(((a,e),c),(b,d))$&19&$((((a,b),e),c),d)$\\
8&$((((b,d),e),a),c)$&20&$(((a,c),(d,e)),b)$\\
9&$((((b,d),a),e),c)$&21&$(((b,e),d),(a,c))$\\
10&$(((a,c),b),(d,e))$&22&$((((a,e),d),c),b)$\\
11&$((((a,c),b),e),d)$&23&$((((b,e),a),d),c)$\\
12&$(((a,e),d),(b,c))$&24&$((((a,b),e),d),c)$\\
\bottomrule
\end{tabular}
\end{center}
The external reticulations $R,S,T,W$ have respective visibility
witnesses $b,c,d,a$. The internal reticulations in $P,U,V$ are
witnessed by $e$, those in $A,B$ by $b$, and that in $C$ by $c$.
This also verifies visibility of the seed directly.

Put $h=k-2$, $D_0=U$, $L_0=b$. For $1\le i\le h$, add tree vertices
$D_i,X_i,Y_i$, reticulations $F_i,G_i$, and leaves $f_i,g_i$, with
\[
\begin{array}{c|l|c|l}
D_i&D_{i-1},F_i,G_i&F_i&f_i\\
X_i&L_{i-1},F_i&G_i&g_i\\
Y_i&X_i,G_i&&
\end{array}
\qquad L_i=Y_i.
\]
Replace $P\to U$ by $P\to D_h$ and $B\to b$ by $B\to L_h$.
Each $D_i$ uses $(((x,F_i),G_i),x)$, with $x=D_{i-1}$; each new
binary vertex uses the binary template. The network has $2k$
external and $3k$ internal reticulations. It is acyclic and simple.
Its internal reticulations on the upper chain are witnessed by $e$,
those on the lower chain by $b$; the new external ones have their
own leaf children as witnesses. The old witnesses remain valid.

Each new pair has five states: both leaves below, just one above,
or both above either along the chain or as a cherry. For every new
leaf $z$, restriction of the displayed tree to $\{b,e,z\}$ gives
\begin{equation}\label{eq:triple-decoder}
 \begin{cases}
 bz\mid e,&z\text{ is below},\\
 ez\mid b,&z\text{ is above and }R\text{ selects }P,\\
 be\mid z,&z\text{ is above and }R\text{ selects }V.
 \end{cases}
\end{equation}
The notation $xy\mid z$ denotes the rooted triple with cherry $xy$.
Indeed, the lower chain ends at $b$. If $R$ selects $P$, the root
separates $b$ from the upper chain containing $e$; if it selects $V$,
both $b,e$ lie below that chain. These statements also hold when
the two new leaves form a cherry.

Thus the output recovers both parent choices in each new pair.
When both leaves are above, their cherry recovers the local choice;
the other option cannot create that cherry because its continuation
contains $e$. Restricting to the original five leaves recovers
$(u,v)$ except for its single ambiguous pair. Any new leaf above
distinguishes that pair by \eqref{eq:triple-decoder}. If every new
leaf is below, the old collision persists, since both outputs replace
$b$ in $T_*$ by the same lower caterpillar. Therefore the $25\cdot5^h$
states have exactly one double fibre and all other fibres are single:
\[
 d(N_k)=25\cdot5^h-1=5^k-1.
\]
This completes the boundary construction and proves
Theorem~\ref{thm:defect-strip}.

\section{The first line below the upper band}\label{sec:adjacent-line}
Write $m=n-1$ and $k=3m-r$. Immediately below the upper band,
$k=\lfloor m/2\rfloor+1$. Shared external reticulations become a new
obstruction. In the all-marked binary--ternary pattern with one ordinary
port per component, the $k$ ternaries have $2k$ external incidences but
only $m$ reticulations are available. A shared reticulation prevents two
local additional choices from occurring together, reducing the product
bound by a factor $24/25$. Other component patterns incur direct local
losses. In the odd case, the component budget forces a further loss.
We first prove these upper bounds, then give constructions attaining them.

\subsection{A loss forced by shared reticulations}
\begin{lemma}\label{lem:adjacent-loss}
For $n\ge2$, if $2k>m$, every binary simple RV network satisfies
\begin{equation}\label{eq:adjacent-loss}
 d(N)<\frac{24}{25}\,2^m(5/4)^k.
\end{equation}
\end{lemma}
\begin{proof}
Put $D(a,b)=2^{b-1}(5/4)^{a+2b-3}$ and
$\rho(a,b)=\E F/D(a,b)$. The proof of
Lemma~\ref{lem:defect-bound} gives the quantitative bounds
\[
\begin{array}{c|c}
(a,b)&\rho(a,b)\text{ at most}\\\hline
(1,1),(2,1)&1\\
(3,1)&24/25\\
\text{all other types}&108/125.
\end{array}
\]
Indeed, $(3,1)$ and $(4,1)$ have means at most $3/2$ and $27/16$.
For $b=1,a\ge5$, or for $b\ge2,a+2b-3\ge4$, the switching bound
gives ratio at most $512/625$. The remaining pairs
$(0,2),(1,2),(2,2),(0,3)$ have means at most $1,2,11/4,3$,
which give still smaller ratios.

Let $Q=2^m(5/4)^k$. By \eqref{eq:budgets} and
\eqref{eq:product-bound}, each unmarked ordinary leaf contributes a
factor $4/5$. The desired strict inequality therefore holds if $s>0$,
if a type outside $(1,1),(2,1),(3,1)$ occurs, or if at least two
components have type $(3,1)$. There remain two configurations.

\emph{One quaternary.}
Suppose exactly one component has type $(3,1)$, all others being
binary or ternary with one ordinary port, and $s=0$.
Then $\kappa=m$ and every ordinary port is marked. A ternary with
only one local tree has ratio at most $4/5$, so suppose every ternary
has two local triples. Each admits a tree-child local option.
The quaternary has at most two local trees; if it has only one, the
inequality is already strict. Otherwise deleting the ordinary port $x$
from either local tree leaves the same external tree, say $(y,(z,w))$.
The two options insert $x$ in two of its five possible positions.
Only $(y,(w,(x,z)))$ and $(y,(z,(x,w)))$ are tree-child.
If neither occurs, both options restrict to $(x,(z,w))$ when $y$
is deleted. This loses $1/8$ from the maximal mean $3/2$, giving
$\E F\le11/8<3/2$. Otherwise choose a tree-child option everywhere.
The resulting maximal tree-child refinement has two coincident
switchings by \cite[Theorem~1.1]{MS2026}. Distinct switchings are
distinct effective states, so
$d(N)\le|\Omega|-1<(24/25)Q$.

\emph{Only binaries and ternaries.}
Now $s=0$, and all $k$ ternaries have two local triples.
Their $2k>m$ external incidences force a reticulation with two distinct
ternary parents $u,v$. Keep its two incidence indicators complementary
and decouple all other reticulations. At a ternary,
$F=1+\ind_{\{\text{both external ports active}\}}$.
The additional-choice events at $u,v$ each have probability $1/4$,
but cannot occur together: the shared reticulation chooses only one
parent. Hence
\[
 \E(F_uF_v)=1+\tfrac14+\tfrac14=\tfrac32,
 \qquad
 \frac{3/2}{(5/4)^2}=\frac{24}{25}.
\]
Consequently
\[
 |\Omega|\le2^m\frac32(5/4)^{k-2}=\frac{24}{25}Q.
\]
This argument also covers a second shared reticulation, whose
incidences have already been decoupled. Choosing a tree-child local
option everywhere again supplies a collision in $\Omega$, proving
strictness.
\end{proof}

\subsection{The additional collision in the odd case}
To improve the integer bound by one more unit, we need to locate a
collision and understand when it survives changes elsewhere. An
\emph{ordinary chain} in a binary tree-child refinement follows tree
arcs, rather than arcs entering reticulations. A reticulation branch
is \emph{inactive} when its incoming arc from that chain is not selected.

\begin{lemma}\label{lem:adjacent-collision}
Every binary tree-child network with $n\ge2$ leaves and $n-1$
reticulations has two coincident switchings differing at exactly one
reticulation. More precisely, fix all choices except at a reticulation
$g$ with parents $p,q$. The two outputs coincide if and only if $p,q$
lie on the same ordinary chain and all intervening reticulation
branches are inactive, omitting the arcs into $g$ at the endpoints.
\end{lemma}
\begin{proof}
The reticulated-cherry induction in the proof of
\cite[Theorem~1.1]{MS2026} gives the first assertion. At two leaves,
the unique reticulation has coincident choices. A maximal tree-child
network with at least three leaves has no ordinary cherry, since its
deletion would leave too many reticulations on one fewer leaf. It has
a reticulated cherry. Fix the parent choice making this a cherry,
delete the reticulation leaf, and suppress the resulting unary vertices.
The smaller tree-child network is again maximal. Its adjacent collision
given by induction persists when the fixed cherry is restored.

For the criterion, maximality implies that every tree vertex has one
ordinary child and one reticulation child. The selected subtree $G$
below $g$ is fixed and nonempty. Each parent of $g$ has an ordinary
path to a leaf outside $G$: such a path cannot enter $g$, and entering
its selected descendant subtree by another route would contradict
uniqueness of paths in the switching tree.
Delete $G$ but retain subdivision vertices. The choices at $g$ now
amount to reinserting the same labelled subtree at $p$ or at $q$.
They give the same reduced tree precisely when these sites lie on a
single unary segment, including a possible root stem.
Such a segment cannot follow a selected reticulation arc. Its tree
parent would also retain an ordinary branch with a surviving leaf
outside $G$, and so would be a branching vertex. The segment is
therefore an ordinary chain with every intervening reticulation
branch inactive. Conversely, these conditions make the two insertion
sites identical after unary suppression.
\end{proof}

\begin{figure}[t]
 \centering
 \includegraphics[width=\textwidth]{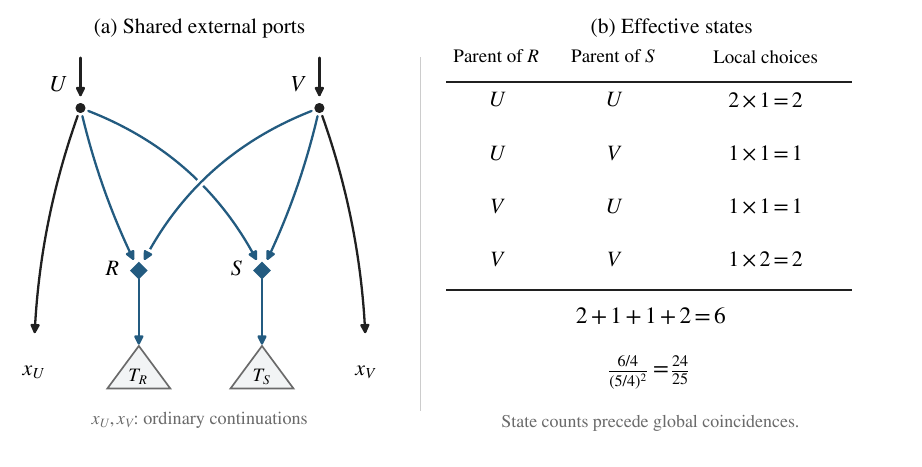}
 \caption{Two ternary components sharing both external reticulations.
 The diagram records port incidences only; it prescribes no ancestry
 relation between $U,V$. Each has one ordinary continuation and two
 distinct local triples. If both reticulations choose the same component,
 it has two effective local choices; if they split, both choices are
 forced. Thus the four external words give six effective states in total.
 These states may still coincide after grafting into the whole network.
 Diamonds represent reticulations.}
 \label{fig:shared-reticulations}
\end{figure}

The next lemma treats the shared pair in
Figure~\ref{fig:shared-reticulations}. Recall that the loss in the
map $\Phi:\Omega\to\mathcal T(N)$ is
\[
 |\Omega|-d(N)=\sum_{T\in\mathcal T(N)}\bigl(|\Phi^{-1}(T)|-1\bigr).
\]
Thus two coincident pairs on four distinct states give a loss of at
least two, even if both pairs have the same image.

\begin{lemma}[Two shared reticulations]\label{lem:two-collisions}
Suppose $\kappa=n-1$, every component has one ordinary port, and every
nonbinary component is ternary with two distinct local triples. If two
ternaries $U,V$ share both their external reticulation children $R,S$,
then
\[
 d(N)\le|\Omega|-2.
\]
\end{lemma}
\begin{proof}
Choose a tree-child local option everywhere, giving a maximal binary
tree-child refinement. Let $g$ be the reticulation of an adjacent
collision from Lemma~\ref{lem:adjacent-collision}, and let $L$ be its
unary ordinary segment. Each of $U,V$ expands into a two-vertex block
whose only reticulation branches lead to $R,S$.

\emph{The collision is at $g\notin\{R,S\}$.}
Neither endpoint of $L$ lies in either block, because its reticulation
child is $g$. Hence $L$ traverses each block wholly or not at all.
It cannot traverse both: that would leave both incoming arcs of each
of $R,S$ inactive. Choose a block $W$ not traversed by $L$ and make
both $R,S$ select it. If $L$ traverses the other block, these choices
were already forced by inactivity along $L$; if it traverses neither,
changing the choices at $R,S$ changes no branch on $L$.

Both local triples at $W$ are now effective. Changing between them
alters a block disjoint from $L$, so the same unary segment still
identifies the two insertion sites of the subtree below $g$. This
remains true even if the second local triple is not tree-child.
For each local triple at $W$, the two choices at $g$ therefore coincide.
The four effective states are distinct, giving a loss of at least two.

\emph{The collision is at $g=R$ or $g=S$.}
By symmetry take $g=R$. Delete the fixed selected subtrees $T_R,T_S$
below both reticulations. The four parent sites in the two blocks now
lie on one unary segment. Indeed, the original $R$-segment was unary;
any part of either two-vertex block outside it has only the $S$ branch,
which has now also been deleted. The selected subtrees $T_R,T_S$ are
nonempty. They are disjoint and contain no parent of $R$ or $S$,
since either possibility would create a cycle through a shared parent block.
The ordinary continuation of the segment supplies a third nonempty
subtree, say $T_0$.

Fix all choices outside these two blocks and reticulations. As in
Figure~\ref{fig:shared-reticulations}, there are six effective states:
two when both reticulations choose $U$, two when both choose $V$,
and one for each split choice. Every state inserts the same three
subtrees $T_R,T_S,T_0$ at the same place in the remaining tree.
There are only three rooted binary trees on these three objects, so
these six states contribute at most three outputs. Their loss is at
least three, which is stronger than required.
\end{proof}

\begin{proposition}\label{prop:adjacent-odd-upper}
For every $k\ge3$,
\[
 \M(2k-1,5k-6)\le6\,5^{k-2}-2.
\]
\end{proposition}
\begin{proof}
Put $m=2k-2$, $Q=2^m(5/4)^k$ and $U=(24/25)Q=6\,5^{k-2}\ge30$.
The local ratios in Lemma~\ref{lem:adjacent-loss} give bounds
$(5/6)U$ if $s>0$, $(9/10)U$ if a component type other than
$(1,1),(2,1),(3,1)$ occurs, and $(24/25)U$ if two quaternaries
occur. Each is at most $U-2$ after taking integers. A ternary with
only one local tree similarly gives $(5/6)U$.

We may therefore assume $s=0$, $\kappa=m$, all ordinary ports are
marked, every ternary has two local triples, and there is at most one
quaternary. We separate the possible quaternary from the case in which
all nonbinary components are ternary.

\emph{A quaternary occurs.}
There are $k-2$ ternaries. If the quaternary has only one local tree,
its mean is at most $1$, giving the stronger bound $(2/3)U$.
If it has two local trees and neither is tree-child, its mean at most
$11/8$ gives $(11/12)U\le U-2$ after rounding. Otherwise a maximal
tree-child refinement exists, so $d(N)\le|\Omega|-1$.
The nonbinary components have $3+2(k-2)=2k-1>m$ incidences. Hence
some reticulation has both parents at nonbinary components.
Majorize their local factors by
$1+\ind_{\{\text{both active}\}}$ at a ternary and
$1+\ind_{\{\text{at least two active}\}}$ at the quaternary.
Decouple all other reticulations first. For the final shared edge,
the remaining independent indicators have positive probability of
making the local increment one at each endpoint. Its decoupling
increment is therefore strictly positive. The product of independent
means of these majorants gives $U$, so $|\Omega|<U$.
Integrality and the tree-child collision imply $d(N)\le U-2$.

\emph{All $k$ nonbinary components are ternary.}
Let $G$ be the simple graph joining two ternaries that share a
reticulation. An additional local choice at a ternary requires both
of its external reticulations to choose that component. A set of such
events can therefore occur together exactly when its vertices form
an independent set $J$ of $G$. For an independent set, all $2|J|$
specified parent choices concern distinct reticulations and have
probability $4^{-|J|}$. Expanding the product gives
\[
 |\Omega|=2^m I_G(1/4),\qquad
 I_G(x)=\sum_{J\text{ independent in }G}x^{|J|}.
\]
There are at least two reticulations with two ternary parents, since
$2k$ incidences use only $2k-2$ reticulations. If they induce two
distinct edges of $G$, its independent sets are a proper subset of
those of one edge and $k-2$ isolated vertices. All weights at $1/4$
are positive, so
\[
 |\Omega|<2^m(3/2)(5/4)^{k-2}=U.
\]
The tree-child collision again gives $d(N)\le U-2$.
Otherwise exactly two reticulations join the same pair of ternaries:
there cannot be more, since each ternary has only two external ports.
Now $|\Omega|=U$, and Lemma~\ref{lem:two-collisions} supplies the
required loss of two.
\end{proof}

\subsection{Explicit seeds and a common extension}
The upper bounds suggest a specific construction strategy: start with a
seed whose effective-state map has only one or two double fibres, and
increase its state space without introducing further coincidences.
In both seeds below, every ambiguous pair differs at the same external
reticulation $g$. This reticulation will serve as a \emph{gate}: the
position of a new leaf relative to two reference leaves reveals its
parent choice. The only old ambiguities that remain are those for which
all new leaves take the lower attachment.

In the following skeletons, the ordinary child is always listed first.
Every ordinary port is marked. Binary components use
$\mathsf B(x,y)=((x,y),x)$, and we abbreviate
\[
 \mathsf H(x,y,z)=((x,y),(x,z)),\qquad
 \mathsf C(x,y,z)=(((x,y),z),x).
\]
Here $x$ is the ordinary port and the other arguments are external ports.

\begin{figure}[!t]
 \centering
 \includegraphics[width=\textwidth]{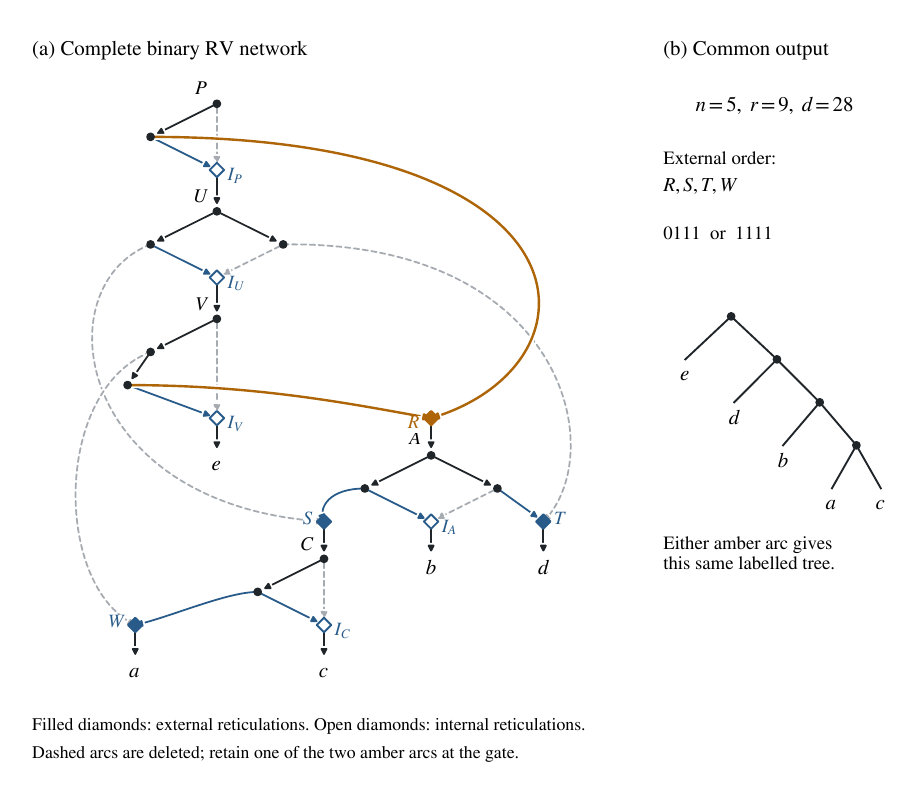}
 \caption{The complete five-leaf seed of
 \eqref{eq:adj-seed-five}. The letters $P,U,V,A,C$ label roots of expanded
 components, and $I_v$ denotes the internal reticulation at the ordinary
 port of component $v$. External words use the component-parent order
 given in the text. Delete the dashed arcs, retain either amber arc at
 $R$, prune unlabelled dead ends, and suppress unary vertices.
 Both choices give the tree in (b): the words $0111$ and $1111$ coincide
 for the shown internal choices. Exchanging the retained parent at
 $I_A$ gives the other common output $(e,((a,c),(b,d)))$.
 Every original vertex and arc is drawn.}
 \label{fig:seed-five-full}
\end{figure}

\paragraph{The five-leaf seed.}
The root is $P$, the leaves are $a,b,c,d,e$, and the child lists are
\begin{equation}\label{eq:adj-seed-five}
\begin{array}{c|l|c|l}
P&U,R&R&A\\
U&V,S,T&S&C\\
V&e,R,W&T&d\\
A&b,S,T&W&a\\
C&c,W&&
\end{array}
\end{equation}
Use $\mathsf H$ at $U,A$ and $\mathsf C$ at $V$.
There are four external and five internal reticulations. The shared
pair $S,T$ has $2+2+1+1=6$ effective states: both select $U$ or both
select $A$, with two local choices in either case, or they split in
one of two ways. Independently, $V$ has five states, giving thirty
in total. Order the parents of $R,S,T,W$ as
$(P,V),(U,A),(U,A),(V,C)$, respectively.
The only coincidences are between words $0111$ and $1111$, for each
of the two local choices at $A$. The mechanism is visible in the
skeleton: the ports $S,T$ at $U$ and $W$ at $V$ are then inactive,
so, after temporarily removing the subtree below $R$, the sites
$P,U,V$ lie on one ordinary segment. Reattaching $R$ at $P$ or
at $V$ therefore gives the same tree. The two surviving local
choices at $A$ give the two common outputs
\[
 (e,(d,(b,(a,c))))\quad\text{and}\quad(e,((a,c),(b,d))).
\]
Figure~\ref{fig:seed-five-full} draws the complete binary expansion and
one of its two ambiguous pairs. All internal parent choices are specified
by the solid arcs, so the coincidence can be followed directly in the
original network, before passing to effective states.

This seed displays $28$ trees. For an explicit check, encode the three
nontrivial proper clusters of a five-leaf tree by the sums of the
weights $1,2,4,8,16$ assigned to $a,b,c,d,e$, respectively.
The resulting increasing triple determines the tree. In the following
table, rows $0,1$ select both $S,T$ at $U$ with its two local trees;
rows $2,3$ select both at $A$ with its two local trees; rows $4,5$
split them as $(U,A)$ and $(A,U)$. The two local trees at a balanced
component are ordered $(z,(x,y)),(y,(x,z))$. Columns $0,1,2$ select
neither, only $R$, or only $W$ at $V$; columns $3,4$ select both,
with $(x,(R,W))$ and $((x,R),W)$, respectively.
\[
\begin{array}{c|ccccc}
 &0&1&2&3&4\\\hline
0&(5,21,29)&(5,18,23)&(17,21,29)&(3,19,23)&(18,19,23)\\
1&(5,24,29)&(5,18,26)&(17,25,29)&(3,19,27)&(18,19,27)\\
2&(5,7,15)&(5,7,15)&(6,14,17)&(6,14,15)&(6,14,30)\\
3&(5,10,15)&(5,10,15)&(10,14,17)&(10,14,15)&(10,14,30)\\
4&(5,10,21)&(5,10,26)&(10,17,21)&(10,11,27)&(10,26,27)\\
5&(5,7,24)&(5,7,23)&(6,17,25)&(6,7,23)&(6,22,23)
\end{array}
\]

\begin{figure}[!t]
 \centering
 \includegraphics[width=\textwidth]{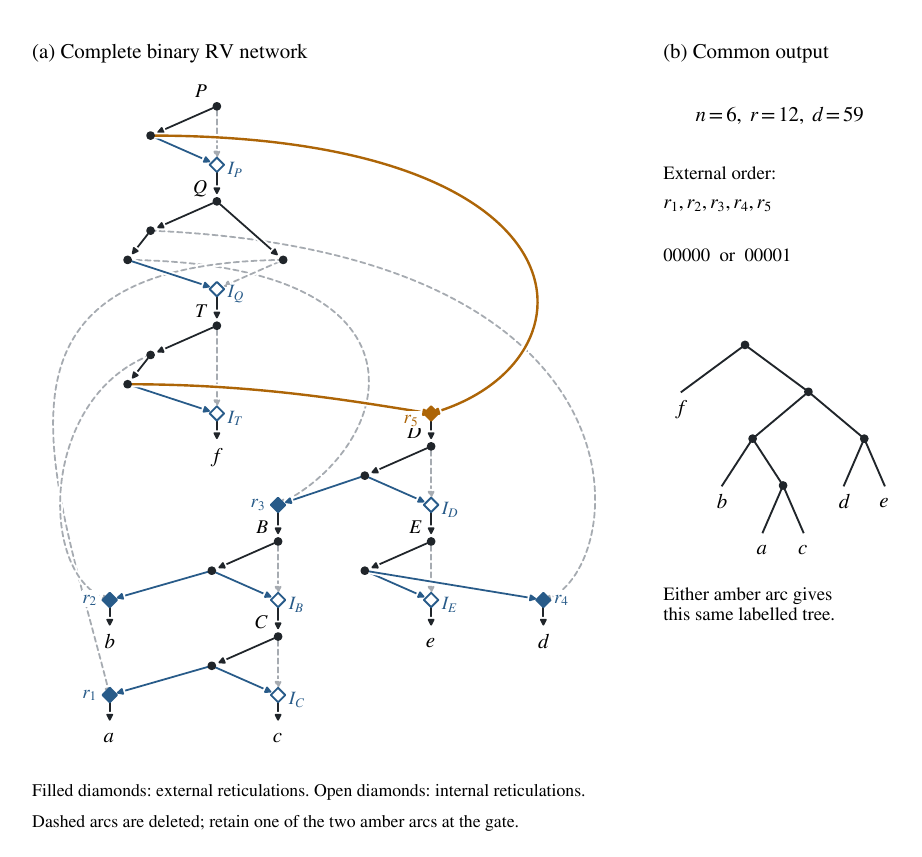}
 \caption{The complete six-leaf seed of
 \eqref{eq:adj-seed-even}, with the same conventions as
 Figure~\ref{fig:seed-five-full}. Letters label roots of expanded
 components; external words refer to the component-parent order in the
 text. Delete the dashed arcs and retain one amber incoming arc at $r_5$.
 After pruning unlabelled dead ends and suppressing unary vertices,
 both words $00000$ and $00001$ give the tree in (b).
 All seven internal and five external reticulations are drawn.}
 \label{fig:seed-six-full}
\end{figure}

\paragraph{The even seed.}
The root is $P$, the leaves are $a,b,c,d,e,f$, and
\begin{equation}\label{eq:adj-seed-even}
\begin{array}{c|l|c|l}
P&Q,r_5&r_1&a\\
Q&T,r_1,r_3,r_4&r_2&b\\
T&f,r_2,r_5&r_3&B\\
D&E,r_3&r_4&d\\
E&e,r_4&r_5&D\\
B&C,r_2&&\\
C&c,r_1&&
\end{array}
\end{equation}
At $Q$ use $(((x,r_3),r_4),(x,r_1))$, with $x=T$;
at $T$ use $\mathsf C(x,r_5,r_2)$, with $x=f$.
This gives five external and seven internal reticulations.
Order the parents of $r_1,\ldots,r_5$ as
$(C,Q),(B,T),(D,Q),(E,Q),(P,T)$.
Let $\eta_i=1$ when $r_i$ selects its second listed parent.
At $Q$, the two local trees remain distinct exactly when at least two
of $r_1,r_3,r_4$ select $Q$. The eight choices of
$(\eta_1,\eta_3,\eta_4)$ therefore give $4\cdot1+4\cdot2=12$
effective local states. Independently, the two external choices at
$T$ give five states, for a total of $12\cdot5=60$.
The outputs can be checked in eight disjoint groups:
\[
\begin{array}{c|rrrrrrrr}
(\eta_1,\eta_3,\eta_4)&000&001&010&011&100&101&110&111\\\hline
\text{local choices at }Q&1&1&1&2&1&2&2&2\\
\text{effective states}&5&5&5&10&5&10&10&10\\
\text{distinct outputs}&4&5&5&10&5&10&10&10
\end{array}
\]
For the last row, apply the reduction below and compare the four
nontrivial proper clusters, using weights $1,2,4,8,16,32$ for
$a,b,c,d,e,f$. The groups have disjoint output sets. Only the words
$00000$ and $00001$ coincide. In this pair, no external port at $Q$
survives and $r_2$ selects $B$, so the path from $P$ to $T$ has no
active reticulation branch apart from the gate $r_5$ itself.
Its two attachment sites therefore reduce to the same site; all
local choices are forced. Their common tree is
\[
 T_*=(f,((b,(a,c)),(d,e))).
\]
The same reduction is displayed in Figure~\ref{fig:seed-six-full} for the
complete six-leaf seed. Its highlighted alternatives occur within
components $P$ and $T$, while all other incoming choices are fixed.

Thus the seed displays $59$ trees.

\paragraph{Finite verification of the seeds.}
The child lists and templates above are complete inputs to the
following elementary reduction, so the seed counts do not require a
census of networks. Write $J(A,B)$ for the unordered pair of its
nonempty arguments, with $J(A,\varnothing)=A$. For each of the
$2^\kappa$ external words, delete unselected external ports from each
of the two local trees obtained by choosing a copy of $x$, suppress
unary vertices using $J$, and retain each distinct local result once.
For every tuple of retained local results, evaluate from the leaves
upward:
\begin{equation}\label{eq:adj-seed-reduction}
 D(a)=a,\qquad D(R)=D(\operatorname{child}(R)),\qquad
 D(v)=L_v[D(w)/w:\ w\text{ is a retained port of }v].
\end{equation}
At each internal vertex of $L_v$, the operation is $J$; let $\Phi$
send the effective state to $D(\operatorname{root})$. Equality is
equality of unordered labelled trees. Applied to
\eqref{eq:adj-seed-five} and~\eqref{eq:adj-seed-even}, this gives the
complete fibre enumerators
\[
 \sum_{T}z^{|\Phi^{-1}(T)|}
 =26z+2z^2\quad\text{and}\quad58z+z^2,
\]
respectively, with the repeated states specified above.
The accompanying standalone verifier implements precisely this
recursion from the displayed inputs. These are finite construction
checks on $30$ and $60$ states, not computations of an extremal upper
bound. The skeletons are simple and acyclic. In the listed reticulation
orders, their external witnesses are respectively
$(b,c,d,a)$ and $(a,b,c,d,e)$;
every internal reticulation is witnessed by the leaf at the end of
its component's ordinary path. Thus both expansions are RV.

\begin{lemma}\label{lem:adjacent-extension}
For every $h\ge0$, the six- and five-leaf seeds yield RV networks
with parameters and display counts
\[
 (n,r,d)=(6+2h,12+5h,60\,5^h-1),
 \quad(5+2h,9+5h,30\,5^h-2),
\]
respectively.
\end{lemma}
\begin{proof}
For the even seed set $(p,U_0,q,L_0,u,g,g')=(P,Q,E,e,f,r_5,T)$;
for the five-leaf seed set
$(p,U_0,q,L_0,u,g,g')=(P,U,A,b,e,R,V)$.
Thus $p\to U_0$ is the upper ordinary arc, $q\to L_0$ is the
lower arc ending in the reference leaf $\ell=L_0$, and the gate $g$
has parents $p,g'$.
In both seeds, $p$ is the root, the upper ordinary path reaches $g'$
and then $u$, and the path below $g$ reaches $q$ and then $\ell$.
These are the parts of the seed used by the decoder; see
Figure~\ref{fig:extension}.

\begin{figure}[!t]
 \centering
 \includegraphics[width=\textwidth]{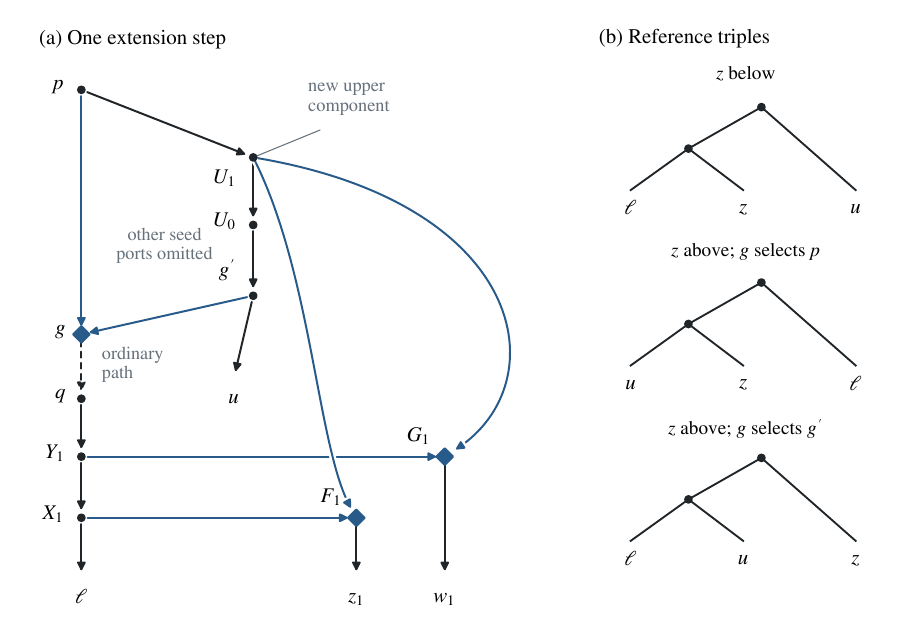}
 \caption{The common extension with one new pair.
 In (a), black arcs are ordinary and blue arcs enter external
 reticulations, shown as diamonds. Other seed ports are omitted;
 the dashed arc represents the ordinary path from $g$ to $q$.
 The internal reticulations associated with marked ordinary ports
 are expanded by the templates in the text, not drawn here.
 Reticulation $F_1$ selects $U_1$ or $X_1$, and $G_1$ selects
 $U_1$ or $Y_1$. Panel (b) shows the three restrictions on
 $\{\ell,u,z\}$ for either new leaf $z$.}
 \label{fig:extension}
\end{figure}

\smallskip\noindent\emph{Adding the pairs.}
For $1\le i\le h$, add tree vertices $U_i,X_i,Y_i$, reticulations
$F_i,G_i$ and leaves $z_i,w_i$, with
\[
\begin{array}{c|l|c|l}
U_i&U_{i-1},F_i,G_i&F_i&z_i\\
X_i&L_{i-1},F_i&G_i&w_i\\
Y_i&X_i,G_i&&
\end{array}
\qquad L_i=Y_i.
\]
Replace $p\to U_0$ by $p\to U_h$ and $q\to L_0$ by $q\to L_h$.
Use $\mathsf C(x,F_i,G_i)$ at $U_i$ and $\mathsf B$ at the new
binary components. Each step adds two leaves and five reticulations.
The new upper internal reticulations have witness $u$, the lower
ones have witness $\ell$, and the new external reticulations have
their own leaf children. Simplicity, acyclicity and the old witnesses
are preserved.

Each new pair has five effective states: both leaves below, one above
in either way, or both above with either local choice.
Here ``above'' means that the leaf's external reticulation selects
$U_i$; ``below'' means that it selects $X_i$ or $Y_i$.
The choices belonging to different pairs are independent at the level
of effective states, so every step multiplies the state count by five.

\smallskip\noindent\emph{Recovering the choices.}
For any new leaf $z$, restriction to $\{\ell,u,z\}$ gives
\[
 \begin{cases}
 \ell z\mid u,&z\text{ below},\\
 uz\mid\ell,&z\text{ above and }g\text{ selects }p,\\
 \ell u\mid z,&z\text{ above and }g\text{ selects }g'.
 \end{cases}
\]
The lower chain ends at $\ell$. Selecting $p$ at $g$ separates this
chain from the upper chain containing $u$ at the root; selecting $g'$
puts both reference leaves below the upper chain. Thus the output
recovers each new leaf's position. When both leaves of a pair are
above, their cherry recovers the local choice, since the other choice
has an ordinary continuation containing $u$.

\smallskip\noindent\emph{Counting the remaining coincidences.}
First delete all new leaves from the output. This recovers the seed
state except for its listed ambiguous pair or pairs. Every such pair
differs at $g$.
If at least one new leaf is above, its reference triple reveals the
choice at $g$ and resolves the seed ambiguity. All new attachment
choices and all effective local choices have already been recovered,
so the entire effective state is determined.
If all new leaves are below, there is a unique attachment pattern,
and each old coincidence persists: both outputs replace $\ell$ by
the same lower caterpillar. Hence the extended state sets have
respectively one and two double fibres, all other fibres being single.
Their sizes are $60\,5^h$ and $30\,5^h$,
which proves the claimed counts.
\end{proof}

\begin{theorem}\label{thm:adjacent-line}
For every integer $k\ge3$,
\begin{equation}\label{eq:adjacent-line}
 \boxed{\begin{aligned}
 \M(2k,5k-3)&=12 \cdot 5^{k-2}-1,\\
 \M(2k-1,5k-6)&=6 \cdot 5^{k-2}-2.
 \end{aligned}}
\end{equation}
These formulas determine the line
$r=\lceil5(n-1)/2\rceil-1$ for every $n\ge5$.
\end{theorem}
\begin{proof}
For the even case, Lemma~\ref{lem:adjacent-loss} and integrality give
the upper bound; Lemma~\ref{lem:adjacent-extension} attains it with
$h=k-3$. For the odd case, Proposition~\ref{prop:adjacent-odd-upper}
gives the upper bound, and the five-leaf extension attains it with
$h=k-3$.
\end{proof}

\section{General upper bounds}\label{sec:general-bound}
The preceding exact regimes leave a central parameter region. We combine
their defect estimates with a uniform exponential bound and a quantitative
loss beyond switching saturation. Put $m=n-1$ and $k=3m-r$ throughout.

\subsection{A uniform exponential bound}
\begin{lemma}\label{lem:uniform-bound}
Every binary RV network with $n\ge2$ leaves satisfies
\begin{equation}\label{eq:uniform-bound}
 d(N)<18^{(n-1)/3}.
\end{equation}
\end{lemma}
\begin{proof}
Set $\beta=(3/2)^{1/3}$ and $\gamma=18^{1/3}$, so that
$\beta\gamma=3$ and $2\beta^2=\gamma$. For a component with
$a$ external and $b$ ordinary ports, we claim
\begin{equation}\label{eq:uniform-local}
 \E F\le\beta^a\gamma^{b-1}.
\end{equation}
For $b=1$, the left side is at most $2-(a+1)/2^a$.
Checking $1\le a\le5$ gives the claim, with equality possible only
at $a=3$; for $a\ge6$, use $\E F\le2<\beta^a$.
For $b=2$ and $a=0,1,2,3$, the respective bounds are
$1,2,11/4,13/4$; for $a\ge4$, use
$\E F\le4<\beta^4\gamma=9/2$.
For $b=3$, the bounds at $a=0,1$ are $3,11/2$;
for $a\ge2$, use $\E F\le8<\beta^2\gamma^2=9$.
These estimates use only the unique tree on two ports, the three
trees on three ports, and the switching bound in all larger restrictions.
Finally, for $b\ge4$, use $\E F\le2^b<\gamma^{b-1}$, since
$\gamma^3=18>16$ and $\gamma>2$.

Lemma~\ref{lem:decoupling} and the component identities now give
\[
 d(N)\le2^\kappa\prod_v\E F_v
 \le2^\kappa\beta^{2\kappa}\gamma^{m-\kappa}=\gamma^m.
\]
If no local factor is strict, every component has $(a,b)=(3,1)$
and local function $f_v(S)=1+\ind_{\{|S|\ge2\}}$.
Then $\kappa=m>0$. Decouple all external reticulations except one.
The other four incidences at its two endpoints are now independent.
With positive probability, exactly one of the other two incidences
is active at each endpoint. Both local increments in the proof of
Lemma~\ref{lem:decoupling} are then positive, so decoupling the last
reticulation strictly increases the expectation. This proves the claim.
\end{proof}

\subsection{A quantitative loss beyond saturation}
The saturation theorem identifies the last parameter values at which no
switching is lost. We now quantify a loss in the \emph{fraction} of
switchings that can give distinct trees. The constant
$\alpha=2037/2048<1$ is chosen to make the component inequalities below
hold simultaneously; it is not claimed to be the optimal global constant.
\begin{proposition}\label{prop:quantitative-gap}
Every binary RV network with $n$ leaves and $r$ reticulations satisfies
\begin{equation}\label{eq:quantitative-gap}
 d(N)\le2^r\alpha^{6r-7(n-1)}.
\end{equation}
The inequality is strict when $6r>7(n-1)$.
\end{proposition}
\begin{proof}
For a component with $a$ external ports, $b$ ordinary ports and $j\le b$
internal reticulations, put $\rho=\E F/2^j$. We prove
\begin{equation}\label{eq:gap-local}
 \rho\le\alpha^{6j-7(b-1)-a/2}.
\end{equation}
If $j<b$, the exponent is negative, since $a+b\ge2$, and
$\rho\le1$ proves a strict inequality. If $j=b\ge7$, the exponent
is nonpositive; equality is possible only at $(a,b,j)=(0,7,7)$.

For $j=b\le6$, Lemma~\ref{lem:repeated-loss} and the elementary
restriction counts give the following upper bounds:
\[
\begin{array}{c|c}
b&\rho\text{ at most}\\\hline
1&1-(a+1)/2^{a+1}\\
2&1-(a+3)/2^{a+2}\\
3&1-5/2^{a+3}\\
4&1-2/2^{a+4}\\
5&1-1/2^{a+4}\\
6&1-1/2^{a+6}.
\end{array}
\]
For $b=1$, zero or one retained external port gives one tree.
For $b=2$, these cases give at most one and three trees, respectively.
For $3\le b\le6$, use the fully repeated bounds $3,14,30,63$
when no external port survives, and $2^b$ otherwise.
When $a+2b\ge14$, the exponent in \eqref{eq:gap-local} is
nonpositive and $\rho<1$ gives strictness.

There remain $41$ pairs with $a+b\ge2$ and $a+2b\le13$.
Let $p=14-2b-a>0$ and denote the displayed bound by $u(a,b)$.
The following table gives the largest $u(a,b)^{2/p}$ in each row:
\[
\begin{array}{c|c|c|c}
b&\text{admissible }a&\text{maximizing }a&\text{maximum}\\\hline
1&1,\ldots,11&10&2037/2048\\
2&0,\ldots,9&8&1013/1024\\
3&0,\ldots,7&7&(1019/1024)^2\\
4&0,\ldots,5&5&(255/256)^2\\
5&0,\ldots,3&3&(127/128)^2\\
6&0,1&1&(127/128)^2.
\end{array}
\]
Each row is checked by $u(a,b)^2\le c_b^p$, where $c_b$ is its last
entry; clearing denominators gives integer inequalities.
Every $c_b$ is strictly below $\alpha$
except the first, and equality with $\alpha$ occurs only at $(a,b)=(10,1)$.
Thus $\rho^2\le\alpha^p$, proving \eqref{eq:gap-local}.
Multiplying these bounds gives
\[
 d(N)\le2^\kappa\prod_v\E F_v
 \le2^r\alpha^{\sum_v(6j_v-7(b_v-1)-a_v/2)}
 =2^r\alpha^{6r-7m}.
\]

For strictness, it remains to consider components of types $(0,7,7)$
and $(10,1,1)$ only. Each component of the latter type contributes
one to the exponent, so such a component exists if $6r>7m$.
Equality in its local mean requires
$f_v(S)=1+\ind_{\{|S|\ge2\}}$ on every subset.
Every external reticulation has both parents at components of this type.
Decouple all reticulations except one. With positive probability exactly
one of the other nine incidences is active at each endpoint. Both local
increments are then one, so the final decoupling is strict. All remaining
factors are positive, because an ordinary port survives.
\end{proof}

\subsection{The combined bound}
For $n\ge2$, define
\[
 c_{m,k}=\begin{cases}1,&2k\le m,\\24/25,&2k>m,\end{cases}
 \qquad
 G(n,r)=\begin{cases}
 2^r,&6r\le7m,\\
 \lceil2^r\alpha^{6r-7m}\rceil-1,&6r>7m.
 \end{cases}
\]
\begin{theorem}\label{thm:general-bound}
For every admissible pair $(n,r)$, with $m=n-1$ and $k=3m-r$,
\begin{equation}\label{eq:general-bound}
\boxed{\begin{aligned}
 \M(n,r)\le\min\bigl\{&(2n-3)!!,\quad
 2^r-\ind_{\{r>R_*(n)\}},\quad G(n,r),\\
 &\lceil18^{m/3}\rceil-1,\quad
 \lceil c_{m,k}2^m(5/4)^k\rceil-1\bigr\}.
\end{aligned}}
\end{equation}
\end{theorem}
\begin{proof}
The first term counts all rooted binary labelled trees. The second is
Theorem~\ref{thm:saturation}. The remaining terms follow from
Proposition~\ref{prop:quantitative-gap}, Lemma~\ref{lem:uniform-bound},
Lemma~\ref{lem:defect-bound} and Lemma~\ref{lem:adjacent-loss}, respectively.
For a strict real bound $d(N)<x$, the corresponding integer bound is
$d(N)\le\lceil x\rceil-1$.
\end{proof}

The exponential constant in \eqref{eq:uniform-bound} is
$18^{1/3}=2.620741\ldots$. For $n\ge4$, every integer parameter
$r>R_*(n)$ satisfies $6r>7(n-1)$, so the factor $\alpha^{6r-7(n-1)}$
quantifies the loss beyond saturation throughout that region.
The factor $24/25$ similarly improves the defect bound outside the
upper band. Both refinements hold independently of the exact constructions.

\section{Beyond reticulation-visible networks}\label{sec:beyond-rv}
Let $M_{\mathrm{PN}}(n,r)$ denote the maximum of $d(N)$ over all simple
rooted binary phylogenetic networks with $n$ labelled leaves and $r$
reticulations, without the visibility condition. Here $n\ge2$ and $r\ge0$.
These classes are nonempty: starting with a tree, one can repeatedly
replace a bifurcation with a triangle, with one reticulation at its
bottom, preserving the two outgoing subtrees.

\subsection{Invisible reticulations and switching saturation}
Cordue, Linz and Semple \cite[Lemma~1]{CLS2014} showed that an invisible
reticulation forces two switchings to display the same tree. We recall
why, since the argument also yields a quantitative refinement.
If $z$ is invisible, every labelled leaf is reachable in $N-z$.
Choosing a rooted arborescence reaching these leaves in $N-z$ and
extending its parent choices to a switching of $N$ gives a displayed
tree whose reduction does not use $z$. Changing only the incoming arc
selected at $z$ therefore gives the same tree.

\begin{corollary}\label{cor:pn-saturation}
For every $n\ge2$ and $r\ge0$,
\[
 M_{\mathrm{PN}}(n,r)=2^r\quad\Longleftrightarrow\quad r\le R_*(n).
\]
Moreover, every network attaining $2^r$ is RV.
\end{corollary}
\begin{proof}
The preceding observation implies that any network attaining $2^r$ is
RV, so the necessary condition follows from Theorem~\ref{thm:saturation}.
The RV constructions in that theorem also belong to the general class,
which proves sufficiency.
\end{proof}

\begin{lemma}\label{lem:invisible-loss}
Let $u(N)$ be the number of invisible reticulations in a binary
phylogenetic network $N$ with $r$ reticulations. Then
\[
 d(N)\le2^r-u(N).
\]
If $N$ is not RV and $r\ge n\ge4$, then
\[
 d(N)\le2^r-2.
\]
\end{lemma}
\begin{proof}
Regard the switchings as vertices of the $r$-dimensional hypercube,
with an edge corresponding to changing a single parent choice
(cf.~\cite{DLS2024}). For each invisible reticulation, the preceding
observation supplies an edge whose endpoints display the same tree.
Choose one such edge per invisible reticulation. These edges form a
forest: their coordinates are distinct, whereas every cycle in a
hypercube uses each of its coordinates an even number of times.
Each connected component of the forest has a single output, so its
edges account for a loss of at least $u(N)$ from $2^r$.

For the second assertion, it remains to consider $u(N)=1$. If there is
an arc $p\to q$ between two reticulations, choosing the other parent of
$q$ makes $p$ irrelevant to the displayed tree. Changing the incoming
arc at $p$ then gives $2^{r-2}$ disjoint pairs of coincident switchings,
which suffices since $r\ge4$.

Otherwise, let $z$ be the unique invisible reticulation. Deleting all
reticulations and their incident arcs leaves a forest of tree
components, one at the root and one below each reticulation. Let $C$
be the component below $z$. It contains no labelled leaf, since such a
leaf would be dominated by $z$. No other reticulation can have both
parents in $C$: it is visible, and any leaf it dominates would then
also be dominated by $z$.
Let $a$ be the number of other reticulations having a parent in $C$.
Choosing their parents outside $C$ makes $C$ disappear upon pruning,
so changing the choice at $z$ gives $2^{r-1-a}$ disjoint coincident
pairs. If $a\le r-2$, this proves the required loss.

Suppose $a=r-1$. Instead choose every other reticulation's parent in
$C$. All the corresponding child components are distinct and below
$z$. None has a retained outgoing arc to a reticulation. Since each
of their preceding reticulations is visible, each must contain at
least one labelled leaf (otherwise the switching would avoid that
reticulation on every root-to-leaf path). Both parents of $z$ are in
the root component, by acyclicity. The root component contains at most
$n-(r-1)\le1$ labelled leaves. With the choices just fixed, the two
possible attachments of the subtree below $z$ to this component thus
give the same reduced tree. This coincident pair is disjoint from the
pair with every parent chosen outside $C$. The two pairs force a loss
of at least two, as required.
\end{proof}

\begin{corollary}\label{cor:pn-loss}
For $n\ge7$ and $r>R_*(n)$,
\[
 M_{\mathrm{PN}}(n,r)\le2^r-2.
\]
\end{corollary}
\begin{proof}
In this range $r\ge n$ and $r\ge8$. Lemma~\ref{lem:invisible-loss}
applies to non-RV networks. For RV networks put $m=n-1$ and
$\alpha=2037/2048$ as in Proposition~\ref{prop:quantitative-gap}.
Since $6r-7m\ge1$, the loss from $2^r$ is at least
$2^r(1-\alpha)\ge11/8>1$. Integrality gives the assertion.
\end{proof}

\subsection{Strict separation immediately beyond saturation}
By Corollary~\ref{cor:pn-saturation}, every binary network attaining
$2^r$ is RV. We now show that, for every $n\ge7$, no RV network
attains the maximum over all binary networks at the first
reticulation count beyond saturation.

\begin{theorem}\label{thm:pn-separation}
For every $n\ge7$,
\[
 \boxed{M_{\mathrm{PN}}(n,R_*(n)+1)>
        M_{\mathrm{RV}}(n,R_*(n)+1).}
\]
In particular, no RV network maximizes the number of displayed trees
among all binary networks at these parameters.
\end{theorem}

\begin{proof}
We compare explicit non-RV constructions with upper bounds for the
RV class, without enumerating the networks in that class.

\emph{An RV bound for the first four sizes.}
For $7\le n\le10$ the parameter on the line is $r=n+1$.
The component identities \eqref{eq:budgets} give
$\sum_v(j_v-b_v+1)=r-(n-1)=2$. Each summand is at most one,
so at least two components have all ordinary ports marked. Choose two
such components, with $b$ and $c$ ordinary ports, respectively.
For $h\ge j\ge1$, define the local upper bound
\[
 L(h,j)=\begin{cases}
 \min\{2^j,(2h-3)!!\},&h\le3,\\
 14,&h=j=4,\\
 30,&h=j=5,\\
 63,&h=j=6,\\
 2^j,&\text{otherwise},
 \end{cases}
\]
where $(-1)!!=1$. The bound follows from the switching bound, the
number of labelled trees and Lemma~\ref{lem:repeated-loss}. It is
nondecreasing in $h$ for fixed $j$.

Put $K=r-b-c\ge\kappa$, where $\kappa$ is the number of external
reticulations. For each of these $\kappa$ reticulations, assign its
two complementary incidence indicators to the chosen two components,
keeping any actual incidence at either component and adding dummy
incidences where necessary. (If neither incidence is present, assign
one to each arbitrarily.) Because the parents of an external
reticulation belong to distinct components, this is always possible.
For an external switching, the resulting numbers of selected
incidences are $x$ and $\kappa-x$, each at least the actual count
at its respective component. The remaining internal choices contribute
at most $2^{K-\kappa}$ in the first inequality of
\eqref{eq:product-bound}. Introduce $K-\kappa$ more independent pairs
of complementary dummy incidences to absorb this factor. By
monotonicity of $L$, neither local bound decreases. Over these $2^K$
choices, the two incidence counts are $s,K-s$ with multiplicity
$\binom Ks$. It follows that
\begin{equation}\label{eq:pn-small-rv}
 d(N)\le B_r(b,c):=\sum_{s=0}^K\binom Ks
               L(b+s,b)L(c+K-s,c).
\end{equation}
There are at least two components, so $\kappa\ge1$ and $K\ge1$.
For $r=8,9,10,11$, direct evaluation of these integer sums over
$1\le b\le c$, $b+c\le r-1$ gives respective maxima
$228,480,988,2008$ (each attained at $b=c=1$ in the relaxed bound).
In particular,
\begin{equation}\label{eq:pn-small-rv-bound}
 M_{\mathrm{RV}}(n,n+1)\le 2^{n+1}-4n\qquad(7\le n\le10).
\end{equation}

\emph{Non-RV witnesses.}
For a sequence of labels or subtrees $(a_1,\ldots,a_h)$, write
$C(a_1,\ldots,a_h)=(a_1,C(a_2,\ldots,a_h))$, with a singleton
unchanged. This is a rooted caterpillar when the entries are leaves;
empty entries are omitted, and the empty sequence represents an absent
subtree. The last two entries form an unordered pair.

For $7\le n\le12$, take an upper caterpillar with sequence
$(z,1,2,\ldots,n,z)$ and a lower caterpillar with sequence $Q_n$, obtained
from $(1,\ldots,n)$ by reversing successive blocks of three (including
the final incomplete block). Replace the two upper occurrences of $z$
by one reticulation with the lower caterpillar as its child. Replace
the two occurrences of every ordinary label $i$, one in each
caterpillar, by a reticulation with the labelled leaf $i$ as its child.
Here replacing two occurrences means deleting the two terminal
vertices and joining their parents to the new reticulation, as in
Section~\ref{sec:saturation}. Figure~\ref{fig:pn-caterpillars} shows the
sequences for $n=7$. The construction is binary, acyclic and simple;
$z$ is invisible since each leaf can be reached using its upper parent.
There are $n+1$ reticulations.

For $13\le n\le16$, use two markers $x,y$, each occurring twice in the
upper sequence, and two lower sequences $A,B$ which partition the
ordinary labels. The sequences are specified in
Table~\ref{tab:pn-orders}. Each marker defines a reticulation above its
corresponding lower caterpillar ($A$ for $x$, $B$ for $y$), and every
ordinary label again defines a terminal reticulation. These networks
are also binary, acyclic and simple, and have $n+2$ reticulations,
exactly two of which are invisible. In both families all terminal
reticulations are visible. No marker's two occurrences form a cherry.

The counts can be reproduced by the following finite procedure, using
only the specified sequences. For every subset $S\subseteq[n]$ of
labels choosing their lower parents, and for each choice of one
occurrence of every marker in the upper sequence:
\begin{enumerate}
 \item Delete the ordinary labels in $S$ from the upper sequence and
       the unchosen occurrences of the markers.
 \item Replace each retained marker by the caterpillar formed by its
       lower sequence restricted to $S$, omitting it if empty.
 \item Form $C$ of the resulting sequence, and insert its canonical
       unordered-tree code into a set.
\end{enumerate}
A code is a leaf label or the recursively sorted pair of its children's
codes, so equality of codes is exactly labelled tree isomorphism.
The procedure ranges over all switchings; the omissions and substitutions
implement pruning and suppression. For instance, for the one-marker
family, putting $T=[n]\setminus S$ and $D=C(Q_n|_S)$, the two outputs are
$C(D,t_1,\ldots,t_h)$ and $C(t_1,\ldots,t_h,D)$, where
$T=\{t_1<\cdots<t_h\}$.
The exact cardinalities of the code sets are given in
Table~\ref{tab:pn-comparison}. The finite counts can also be obtained
by switching directly on the constructed digraphs. The accompanying
verification code implements both methods and checks the finite inequalities.

\begin{figure}[!htbp]
 \centering
 \includegraphics[width=.9\textwidth]{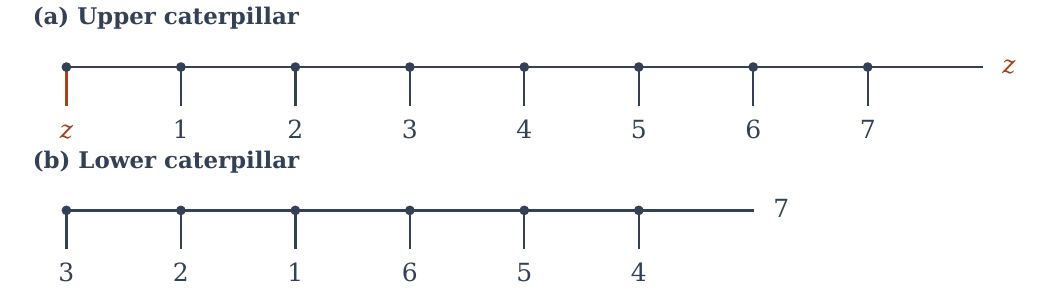}
 \caption{The two caterpillars for the seven-leaf non-RV witness.
 The two ports marked $z$ give a reticulation above the lower
 caterpillar. Each numbered port occurs once in each caterpillar;
the two occurrences give a terminal reticulation with that leaf as
 its child. The resulting network has eight reticulations and displays
 231 distinct trees.}
 \label{fig:pn-caterpillars}
\end{figure}

\begin{table}[!htbp]
 \centering\small
 \begin{tabular}{rll}
 \toprule
 $n$ & Sequence & Order \\
 \midrule
 13 & Upper & $x,y,4,2,6,9,10,11,12,x,8,13,7,1,3,y,5$\\
    & $A$ & $4,2,6,5,3,1$\\
    & $B$ & $9,12,11,10,13,8,7$\\[2pt]
 14 & Upper & $x,y,4,2,6,10,11,12,13,x,9,7,14,8,1,3,y,5$\\
    & $A$ & $7,4,2,6,5,3,1$\\
    & $B$ & $10,13,12,11,14,9,8$\\[2pt]
 15 & Upper & $x,y,4,2,6,10,11,12,13,x,9,7,14,8,15,1,3,y,5$\\
    & $A$ & $7,4,2,6,5,3,1$\\
    & $B$ & $10,13,12,11,14,15,9,8$\\[2pt]
 16 & Upper & $16,x,y,4,2,6,11,12,13,14,x,10,7,15,9,8,1,3,y,5$\\
    & $A$ & $7,4,2,6,5,8,3,1$\\
    & $B$ & $11,14,13,16,12,15,10,9$\\
 \bottomrule
 \end{tabular}
 \caption{Sequences defining the four witnesses with two invisible
 reticulations. Markers $x,y$ attach the lower caterpillars $A,B$,
 respectively, to one of two positions in the upper caterpillar.}
 \label{tab:pn-orders}
\end{table}

\begin{table}[!htbp]
 \centering
 \begin{tabular}{rrrr}
 \toprule
 $n$ & $r=R_*(n)+1$ & RV upper bound & $d(N)$ of witness\\
 \midrule
 7 & 8 & 228 & 231\\
 8 & 9 & 480 & 484\\
 9 & 10 & 988 & 993\\
 10 & 11 & 2008 & 2013\\
 \midrule
 11 & 12 & 4052 & 4058\\
 12 & 13 & 8147 & 8151\\
 13 & 15 & 31726 & 31815\\
 14 & 16 & 63794 & 63929\\
 15 & 17 & 128278 & 128712\\
 16 & 18 & 257942 & 258671\\
 \bottomrule
 \end{tabular}
 \caption{Comparison on the first line beyond saturation. The first
 four RV bounds follow from \eqref{eq:pn-small-rv-bound}; the last six
 are the strict quantitative bound of Proposition~\ref{prop:quantitative-gap}
 rounded to integers. The last column counts distinct outputs of the
 explicit non-RV witnesses, not the maxima for general networks.}
 \label{tab:pn-comparison}
\end{table}

\emph{Extension to arbitrary $n$.}
Put $m=n-1=6q+t$, $0\le t\le5$. On the line $r=R_*(n)+1$ we have
$6r-7m=6-t$. For each of the six witnesses with $11\le n\le16$,
the count in Table~\ref{tab:pn-comparison} is greater than the real
bound $2^r\alpha^{6-t}$, not merely its integer rounding (these
comparisons are rational inequalities). Graft the injective
seven-leaf, seven-reticulation network of
Lemma~\ref{lem:local-injectivity} at any labelled leaf of a witness.
As in the proof of Theorem~\ref{thm:saturation}, restriction to the
fixed new clade and contraction of that clade recover the two trees,
so this graft transforms
\[
 (n,r,d)\longmapsto(n+6,r+7,128d).
\]
The resulting network is simple and binary and stays on the first line
beyond saturation. The exponent $6r-7(n-1)$ is unchanged, and the real
RV upper bound is multiplied by $128$. Thus strict separation is
preserved. The six consecutive seed sizes $11,\ldots,16$ cover all
residue classes modulo six. Together with the four comparisons for
$7\le n\le10$, this proves the theorem.
\end{proof}

\FloatBarrier
\section{Discussion}\label{sec:discussion}
The two exact bands show how the arrangement of reticulations controls
the number of distinct trees. Below the saturation threshold, suitable
networks preserve all parent choices as different topologies. Within the
upper band, the maximum instead decreases as the prescribed number of
reticulations increases. The component budget forces coincidences even
in an extremal network. The first line below this band identifies an
additional source of dependence: shared external ports give the factor
$24/25$, and two shared reticulations force the second collision in the
odd case.

The upper-band and adjacent-line constructions make these losses explicit.
Their finite seeds have
one or two double fibres, and the reference-triple decoder explains why
the extensions preserve exactly those ambiguities. This separation
between effective states and distinct output trees is also what allows
the component inequalities to yield general bounds.

The comparison with general binary networks highlights a different
role of visibility. Although both classes have the same saturation
threshold, every binary network attaining $2^r$ is reticulation-visible.
At the very next reticulation count, for every $n\ge7$, all
maximizers in the general class are non-RV. Invisible reticulations
necessarily cause some switchings to yield the same tree, yet the
caterpillar constructions show that allowing them can reduce the
overall loss relative to the RV constraint.

In a reconstruction that requires a network to display a set
$\mathcal A$ of distinct trees on the same taxon set, any RV candidate
with parameters $(n,r)$ must satisfy
\[
 |\mathcal A|\le d(N)\le\M(n,r).
\]
The general bounds therefore give necessary compatibility conditions
within the RV class. The exact constructions show when these cardinality
bounds are attainable. Attainment of a cardinality bound does not imply
that an arbitrary input collection of that size is displayed by an
extremal network; the topologies of the input trees remain relevant.

Determining $\M(n,r)$ throughout the central region and characterizing
all extremal networks remain natural problems. Determining
$M_{\mathrm{PN}}(n,R_*(n)+1)$ exactly is a further open question raised
by the separation theorem.

\bibliographystyle{plainnat}
\bibliography{references}
\end{document}